\documentclass[10pt]{amsart}
\usepackage{amsmath,amssymb,amsthm,amsfonts,mathrsfs,amsopn}
\usepackage[all]{xy}
\usepackage{dsfont}
\usepackage{hyperref}
\usepackage{color}
\usepackage{esint}
\usepackage{mathtools}
\mathtoolsset{showonlyrefs}
\usepackage{slashed}
\usepackage{microtype}
\usepackage{faktor}
\usepackage{tikz-cd}
\usepackage{amscd}

\usepackage[margin=0.8in]{geometry}

\newcommand{\Abracket}[1]{\left\langle#1\right\rangle}
\newcommand{\parenthesis}[1]{\left(#1\right)} 
\newcommand{\braces}[1]{\left\{#1\right\}} 

\newcommand{\R}{\mathbb{R}}
\newcommand{\C}{\mathbb{C}}
\newcommand{\bZ}{\mathbb{Z}}

\DeclareMathOperator{\Tr}{Tr}

\newcommand{\cB}{\mathcal{B}}   
\newcommand{\cP}{\mathcal{P}}   
\newcommand{\one}{\mathbf{1}}   

\newcommand{\dd}{\mathop{}\!\mathrm{d}}
\newcommand{\eps}{\varepsilon}
\newcommand{\p}{\partial}
\newcommand{\sph}{\mathbb{S}}

\newcommand{\D}{\slashed{D}}

\newcommand{\snabla}{\slashed{\nabla}} 

\newcommand{\II}{\mathrm{I\hspace*{-0.4ex}I}} 

\newcommand{\CHI}{\mathbf{B}}

\newcommand{\dv}{\dd{\vol}}

\DeclareMathOperator{\codim}{codim}

\DeclareMathOperator{\diag}{diag}
\DeclareMathOperator{\Dom}{Dom}

\DeclareMathOperator{\diverg}{div}
\DeclareMathOperator{\dist}{dist}
\DeclareMathOperator{\Eigen}{Eigen}
\DeclareMathOperator{\End}{End}

\DeclareMathOperator{\id}{Id}

\DeclareMathOperator{\Ran}{Ran} 
\DeclareMathOperator{\rank}{rank}

\DeclareMathOperator{\Span}{Span}

\DeclareMathOperator{\Spect}{Spect} 

\DeclareMathOperator{\spt}{spt}

\DeclareMathOperator{\vol}{vol}

\newtheorem{thm}{Theorem}[section]

\newtheorem{lemma}[thm]{Lemma}
\newtheorem{prop}[thm]{Proposition}
\newtheorem{cor}[thm]{Corollary}
\newtheorem{rmk}[thm]{Remark}

\allowdisplaybreaks[2]
\title{Asymptotics and convergence of weighted chiral Dirac eigenvalues under excision}



\thanks{P.S. and R.W. are partially supported by the Fundamental Research Funds for the Central Universities and Beijing Institute of Technology Research Fund Program for Young Scholars.
R.W. is partially supported by Beijing Natural Science Foundation No. 1262018.}

\author[Z. Qiu]{Zixuan Qiu}
\address{Zixuan Qiu, School of mathematics and statistics, Beijing Institute of Technology, Zhongguancun South Street No. 5, 100081 Beijing, P.R.China.}
\email{ZixuanQiu@bit.edu.cn}
\author[P. Shi]{Pengshuai Shi}
\address{Pengshuai Shi, School of mathematics and statistics, Beijing Institute of Technology, Zhongguancun South Street No. 5, 100081 Beijing, P.R.China.}
\email{shipengshuai@bit.edu.cn}
\author[R. Wu]{Ruijun Wu}
\address{Ruijun Wu, School of mathematics and statistics, Beijing Institute of Technology, Zhongguancun South Street No. 5, 100081 Beijing, P.R.China.}
\email{ruijun.wu@bit.edu.cn}
\date{}
\begin{document}
\begin{abstract}
We study the weighted Dirac spectrum under excision of shrinking tubular neighborhoods of a closed submanifold of codimension at least two in a closed connected Riemannian spin manifold.
We impose a local chiral boundary condition and allow bounded weights that are positive definite almost everywhere.
For each weighted closed eigenvalue, we establish an asymptotic expansion of the corresponding spectral cluster, whose leading coefficients are determined by a symmetric bilinear form on the corresponding closed eigenspace, defined by integration over the submanifold. 
The positive and negative eigenvalues converge term by term with index shifts governed by the chiral decomposition of harmonic spinors.
Along convergent eigenvalue sequences, zero-extended normalized eigenspinors converge strongly along a subsequence, and the corresponding cluster projections converge in operator norm, in both ordinary and weighted~$L^2$ spaces.
\end{abstract}
\maketitle
\section{Introduction}\label{sec:Intro}
The spectra of elliptic operators on a domain reflect the properties of the Riemannian geometry in the domain.
This leads us to consider the continuity of the spectra with respect to various perturbations.
When the perturbation is small, it is expected that there is only negligible effect on the spectra.
This has been shown to be the case for the Laplace--Beltrami operator in~\cite{Anne2021WildlyPerturbed,Chavel1978SpectraDomain,Chavel1984eigenvalues,Rauch1975WildlyPerturbed} for excision of a shrinking tubular neighborhood of a submanifold with codimension at least two.
In~\cite[Chapter IX]{Chavel1984eigenvalues} the negligible effect on the heat kernels was investigated, which relies essentially on the effect on eigenvalues, using the analysis of Brownian motions. For a one-dimensional perturbation in a three-dimensional space, this is related to the \emph{fireman's pole problem}, while for a zero-dimensional perturbation in a three-dimensional space, this is related to the \emph{crushed ice problem}. In this work we consider the weighted Dirac spectrum, another fundamental elliptic spectrum arising in relativistic quantum mechanics and governing the dynamics of spin-$\tfrac{1}{2}$ fermions, and display a similar phenomenon.

Let $(M^n,g)$, with dimension $n\ge2$, be a connected closed Riemannian spin manifold with a fixed spin structure.
We work on the graded spinor bundle $\Sigma_g M$ of complex rank $2^{\lfloor(n+1)/2\rfloor}$ as in~\cite[Section 3.1]{Shi2026HyperhemiSphericalRadius}: when $n$ is even, $\Sigma_g M$ is the irreducible complex spinor bundle $\mathbb{S}M$ with grading induced by the complex volume element; when $n$ is odd, we take~$\Sigma_g M=\mathbb{S}M\oplus\mathbb{S}M$ with off-diagonal Clifford multiplication.
We denote the associated Dirac operator by~$\D$. In either parity, $\Sigma_g M$ carries a parallel, self-adjoint, complex-linear chirality operator~$G$ anticommuting with Clifford multiplication.
In particle physics, chirality distinguishes left- and right-handed
components of Dirac spinors and plays a central role in parity
violation in weak interactions~\cite[Sections 2--3]{Bilenky2018Physics}.
The imbalance between zero modes of opposite chirality is measured
by the chiral Dirac index and is related to the chiral anomaly~\cite{FriedanWindey1984Supersymmetric}.
In a general abstract setting we consider weights from the space
\begin{align*}
\cP\mathrel{\coloneqq}\bigl\{A\in L^\infty(M;\End_\R(\Sigma_g M)):
A=A^*,\ A(x)>0\text{ for a.e. }x\in M\bigr\}.
\end{align*}
Throughout, $\Abracket{\cdot,\cdot}$ denotes the real part of the Hermitian product on spinors, $A^*$ is the fibrewise adjoint with respect to this real inner product, and $A(x)>0$ means positive definite on the fibre space~$(\Sigma_g M)_x$.
We call~$\lambda\in\R$ a \emph{weighted closed eigenvalue} if there exists a nonzero spinor~$\psi\in H^1(M,\Sigma_g M)$ such that
\begin{align*}
\D\psi=\lambda A\psi\qquad\text{on }M.
\end{align*}
We write $\Eigen(\D,A,\lambda)$ for the weighted eigenspace of $\D$ associated to $A$ and $\lambda$, and call its nonzero elements weighted eigenspinors.
Since $A$ is only assumed to be real linear, $\Eigen(\D,A,\lambda)$ need not be a complex vector space when $\lambda\neq0$, so weighted eigenvalues are counted with real multiplicities throughout.
The zero eigenspace $\Eigen(\D,A,0)=\ker\D$, however, is a complex vector space independent of~$A$.

The particular case~$A=\id$ corresponds to the unweighted Dirac operator on~$\Sigma_g M$, for which the negligible effect on Dirac spectra is not yet fully analyzed.
Scalar-weighted Dirac eigenvalue problems also arise naturally in conformal geometry: the mean curvature enters as a scalar coefficient in spinorial Weierstrass representations of surfaces in Euclidean space~\cite{Friedrich1998Representation,Taimanov1997modified,Taimanov1998Weierstrass}; super-Liouville systems involve exponential weights on closed surfaces~\cite{Jevnikar2020existence,Jevnikar2021SuperLiouville,Jost2007super} and in boundary value problems~\cite{Han2025superLiouville}; and spinorial Yamabe-type equations involve a power of the spinor norm~\cite{Ammann2003Habil,Ammann2009smallest,Bartsch2022Yamabe,Isobe2024Yamabe,Isobe2023Yamabe}.
More generally, symmetric endomorphism-valued weights arise from linearizations of nonlinear Dirac equations, motivating our admissible class~$\cP$ of bounded weights that are positive definite almost everywhere and need not admit a uniform positive lower bound.
Variational characterizations and continuity of weighted Dirac eigenvalues under changes of the weights were studied in~\cite{Qiu2026Continuity,Qiu2025weighted}.

Let $Y\subset M$ be a nonempty smooth closed embedded submanifold of codimension $q\ge 2$, not necessarily orientable, with normal injectivity radius~$\rho_{_Y}>0$.
For $0<\eps<\rho_{_Y}/2$, let
\begin{align*}
    U_\eps(Y)\coloneqq \braces{x\in M\;\mid\;\dist_g(x,Y)<\eps}, & &
    M_\eps\coloneqq M\setminus U_\eps(Y).
\end{align*}
Then~$M_\eps$ is a spin manifold with boundary, equipped with the induced metric, spin structure, restricted graded spinor bundle $\Sigma M_\eps\coloneqq \Sigma_gM|_{M_\eps}$, and restricted weight~$A$.
Writing $\mathbf{n}_\eps$ for the inward unit normal pointing away from~$Y$ along $\p M_\eps$, $\gamma(\cdot)$ for the Clifford multiplication on $\Sigma M_\eps$, and $\operatorname{Tr}_\eps$ for the Sobolev boundary trace operator, we impose the local chiral boundary condition
\begin{align*}
\CHI^+_\eps\operatorname{Tr}_\eps u=\tfrac12\bigl(\id - \gamma(\mathbf{n}_\eps)G\bigr) \operatorname{Tr}_\eps u= 0, \qquad \text{on } \p M_\eps,
\end{align*}
and denote the resulting self-adjoint Dirac operator on $L^2(M_\eps,\Sigma M_\eps)$ by $\D_\eps$.
We call $\lambda\in\R$ a \emph{weighted chiral Dirac eigenvalue}, or simply a \emph{weighted chiral eigenvalue}, if $\D_\eps u = \lambda A u$ for some nonzero $u\in\Dom(\D_\eps)$.
Since~$M$ and~$M_\eps$ are compact, the weighted spectra of~$\D$ and~$\D_\eps$ consist of real eigenvalues unbounded in both directions of~$\R$.
For~$\Omega=M$ or~$\Omega=M_\eps$, the natural inner product is $(u,v)_{L^2_A(\Omega)}\coloneqq\int_\Omega\Abracket{Au,v}\dv_g$, which defines a real Hilbert space $L^2_A(\Omega)$ of measurable spinors with finite norm $\|u\|_{L^2_A(\Omega)}\coloneqq(u,u)_{L^2_A(\Omega)}^{1/2}$; see Section~\ref{subsec:closed-dirac} for details.

In this setting, the grading defined by~$G$ governs how each weighted closed eigenvalue splits under excision. We write~$\nu\in\R$ for a distinct weighted closed eigenvalue, possibly zero. Since $A$ is bounded, elliptic regularity applied to $\D\varphi = \nu A\varphi$ places $\Eigen(\D,A,\nu)$ inside $W^{1,p}(M)$ for every $1 < p < \infty$; see \cite[Chapter 3]{Ammann2003Habil}. Hence every spinor in $\Eigen(\D,A,\nu)$ admits a continuous representative and a well-defined restriction to~$Y$.
On the real space $\Eigen(\D,A,\nu)$, we consider the symmetric bilinear form
\begin{align}
    (\varphi,\xi)
    \mapsto  \vol(\sph^{q-1})\int_Y\Abracket{G\varphi,\xi}\,\dv_Y,
    \qquad \varphi,\xi\in\Eigen(\D,A,\nu),
\end{align}
where $\dv_Y$ denotes the induced Riemannian volume density on~$Y$; see~\cite[Chapter 16]{Lee2013SmoothMfld}. 
Here $G$ acts on the spinor fibres along~$Y$ and need not preserve~$\Eigen(\D,A,\nu)$ when~$\nu\neq 0$; notice that the weight~$A$ enters only through $\Eigen(\D,A,\nu)$ and its inner product, and no trace of~$A$ on~$Y$ is required.
By the Riesz representation theorem, there exists a unique self-adjoint operator $\mathcal L_{\nu,A}$ on $\Eigen(\D,A,\nu)$ with respect to the $L^2_A(M)$-inner product such that
\begin{align}\label{eq:cluster-leading-form}
    (\mathcal L_{\nu,A}\varphi,\xi)_{L^2_A(M)}
    =\vol(\sph^{q-1})\int_Y \Abracket{G\varphi,\xi}\,\dv_Y,
    \qquad \varphi,\xi\in \Eigen(\D,A,\nu).
\end{align}
Denote by $\mu_1\le\cdots\le\mu_m$ the eigenvalues of $\mathcal L_{\nu,A}$, counted with real multiplicity.

Our first main theorem shows that the eigenvalues of $\mathcal L_{\nu,A}$ determine the asymptotics of the weighted chiral eigenvalues converging to~$\nu$.
Fix a tubular radius $r_0 \in (0, \rho_{_Y}/2)$, and for $0 < \eps < r_0/2$ set
\begin{align}\label{eq:tau-eps}
    \tau_\eps \coloneqq
    \begin{cases}
        \eps\bigl(1 + \log(r_0/\eps)\bigr), & q = 2,\\[2pt]
        \eps, & q > 2.
    \end{cases}
\end{align}

\begin{thm}\label{thm:main-asymptotic}
Let $(M^n,g)$, $n\ge 2$, be a connected closed Riemannian spin manifold equipped with the graded spinor bundle $\Sigma_g M$ and a chirality operator $G$.
Let $Y\subset M$ be a nonempty smooth closed embedded submanifold of codimension $q\ge 2$ with normal injectivity radius $\rho_{_Y}>0$, and let $A\in\cP$.
Let $\nu\in\R$ be a weighted closed eigenvalue of real multiplicity $m=\dim_\R\Eigen(\D,A,\nu)$, and let $I=(a,b)$ be a bounded open interval containing $\nu$ such that $[a,b]$ contains no other weighted closed eigenvalues.

Then for all sufficiently small $\eps>0$, the interval $I$ contains exactly $m$ weighted chiral eigenvalues, counted with real multiplicity.
Listed in nondecreasing order as $\ell_1^\eps(A)\le\cdots\le\ell_m^\eps(A)$, they satisfy
\begin{align}
    \ell_j^\eps(A) = \nu + \eps^{q-1}\mu_j + O(\eps^{q-1}\tau_\eps),
    \qquad 1\le j\le m, \qquad \mbox{ as } \eps\searrow 0. 
\end{align}
\end{thm}

Theorem~\ref{thm:main-asymptotic} describes a \emph{cluster phenomenon} around each weighted closed eigenvalue~$\nu$ separately. To compare the positive and negative spectra term by term as~$\eps\searrow 0$, we enumerate the nonzero weighted closed eigenvalues, counted with real multiplicities, as
\begin{align*}
-\infty \leftarrow \cdots \le \lambda_{-2}(A) \le \lambda_{-1}(A) < 0 < \lambda_1(A) \le \lambda_2(A) \le \cdots \to +\infty,
\end{align*}
and use the same signed convention for the weighted chiral eigenvalues $\lambda_k^\eps(A)$ of $\D_\eps$ on $M_\eps$ for $k\in\bZ\setminus\{0\}$, listed as
\begin{align}\label{eq:w-c-eigenvalues}
-\infty \leftarrow \cdots \le \lambda_{-2}^\eps(A) \le \lambda^\eps_{-1}(A) < 0 < \lambda^\eps_1(A) \le \lambda^\eps_2(A) \le \cdots \to +\infty.
\end{align}
For a fixed weight $A\in\cP$, discreteness of the weighted closed spectrum, shown in Lemma~\ref{lemma:weighted closed spectra}, ensures that there is a positive (truncated) gap between the nonzero eigenvalues and zero, namely
\begin{align*}
\sigma(A)\coloneqq\min\{\lambda_1(A),-\lambda_{-1}(A),2\}>0.
\end{align*}
We remark that Lott~\cite{Lott1986eigenvalue} established a uniform positive lower bound for the volume-normalized first nonzero Dirac eigenvalue within a fixed conformal class when the Dirac operator is invertible, and Ammann~\cite{Ammann2003SpinConformal} extended this result to the case of a nontrivial kernel.
Note that, though the unweighted Dirac eigenvalues on the closed manifold are symmetric with respect to~$0$ for Dirac operators on the graded spinor bundle~$\Sigma_g M$ in any dimension, there is generally no symmetry in the chiral boundary case or for the weighted eigenvalues.
We choose $s=\sigma(A)/2$, so that $\D+sA$ is invertible; moreover, for~$\eps>0$ sufficiently small, the operators~$\D_\eps+sA$ are also invertible.
This shift transforms the weighted eigenvalue equation $\D\psi=\lambda A\psi$ into $(\D+sA)\psi=(\lambda+s)A\psi$, and the same relation holds for the weighted chiral eigenvalue problem on~$M_\eps$.

Let~$h_0=\dim_\C\ker\D\geq 0$ so that~$2h_0=\dim_\R\ker\D$.
If~$h_0=0$, we will show that~$\lambda^\eps_k(A)$ converges to~$\lambda_k(A)$ for each~$k\in \mathbb{Z}\setminus\braces{0}$.
A more delicate case is~$h_0>0$.
Note that the Dirac operator with chiral boundary condition has trivial kernel,~$\ker\D_\eps=\braces{0}$; see Section~\ref{sect:boundary}.
Thus, when~$h_0>0$, the zero closed eigenvalue has to arise from nonzero chiral eigenvalues.
Recall that in the Laplacian eigenvalue case, the first Dirichlet eigenvalue on~$M_\eps$, which is positive, converges to~$0$ as~$\eps\searrow 0$, which is the ``zeroth'' eigenvalue for the Laplacian on the closed manifold with constant eigenfunctions; see~\cite[Chapter IX]{Chavel1984eigenvalues}.
The zero Laplacian eigenvalue is simple, and in this convention the~$k$-th Laplacian eigenvalue on~$M_\eps$ with Dirichlet boundary condition converges to the~$(k-1)$-th Laplacian eigenvalue on~$M$.
In contrast, the chiral Dirac eigenvalues may approach~$0$ from either side.
Thus, even though Theorem~\ref{thm:main-asymptotic} shows that precisely~$2h_0$ chiral eigenvalues converge to~$0$, it remains to determine how many of them are positive and how many are negative; this distinction determines the index shifts in the positive and negative spectra.

It turns out that this can be clarified in the chiral setting.
Indeed, since $\D G=-G\D$, the closed harmonic spinors admit the decomposition
\begin{align}\label{eq:kernel-chiral}
\Eigen(\D,A,0)=\ker\D=H^+\oplus H^-,
\qquad
H^\pm\coloneqq\{\psi\in\ker\D:G\psi=\pm\psi\},
\end{align}
which is orthogonal with respect to the ordinary $L^2$-inner product.
Set $h^\pm\coloneqq\dim_\C H^\pm$, so that $h_0=h^++h^-$, with $h^\pm=0$ when $h_0=0$.
At $\nu = 0$, the leading form $\mathcal L_{0,A}$ in~\eqref{eq:cluster-leading-form} is positive semidefinite on $H^+$ and negative semidefinite on $H^-$, so any harmonic spinor vanishing on~$Y$ lies in $\ker\mathcal L_{0,A}$ and the expansion alone need not determine all signs of the small eigenvalues.
To determine the exact signed count near zero, we cut off harmonic spinors of definite chirality in the unweighted problem and pass to a general weight~$A$ by min--max comparison, obtaining the following global convergence result.
\begin{cor}\label{cor:main-eigen}
Under the assumptions of Theorem~\ref{thm:main-asymptotic}, there exists~$\eps_{\mathrm c}>0$ such that for every $0<\eps<\eps_{\mathrm c}$, the interval $(-\frac{\sigma(A)}{2},\frac{\sigma(A)}{2})$ contains exactly $2h_0$ nonzero weighted chiral eigenvalues, counted with real multiplicity, all of which converge to~$0$ as~$\eps\searrow 0$.
Among these small eigenvalues, exactly $2h^+$ of them lie in $(0,\frac{\sigma(A)}{2})$ and $2h^-$ of them lie in $(-\frac{\sigma(A)}{2},0)$.
Moreover, for every fixed $k\ge 1$,
\begin{align*}
\lim_{\eps\searrow 0}\lambda_{k+2h^+}^\eps(A)
=\lambda_k(A),
& &
\lim_{\eps\searrow 0}\lambda_{-(k+2h^-)}^\eps(A)
=\lambda_{-k}(A).
\end{align*}
In particular, when $\ker\D=\{0\}$, the interval $(-\sigma(A)/2,\sigma(A)/2)$ contains no weighted chiral eigenvalue for $0<\eps<\eps_{\mathrm c}$, and the convergence holds without index shifts.
\end{cor}

Let $\D^\pm$ denote the restrictions of the closed Dirac operator~$\D$ from the $\pm 1$-eigensubbundle of~$G$ to the opposite eigensubbundle.
The signed count in Corollary~\ref{cor:main-eigen} recovers the complex index of~$\D^+$.
\begin{cor}\label{cor:index}
Under the assumptions of Theorem~\ref{thm:main-asymptotic}, set $s=\sigma(A)/2$ and denote by $N_\eps^+(s)$ and $N_\eps^-(s)$ the numbers of weighted chiral eigenvalues in $(0,s)$ and $(-s,0)$, respectively, counted with real multiplicities.
Then, for every sufficiently small $\eps>0$,
\begin{align*}
    N_\eps^+(s)-N_\eps^-(s)=2\operatorname{ind}_\C\D^+.
\end{align*}
In particular, when $n$ is even and $G$ is the complex volume element,
\begin{align*}
    N_\eps^+(s)-N_\eps^-(s)=2\widehat A(M).
\end{align*}
\end{cor}
\begin{proof}
Since $(\D^+)^* = \D^-$ and $\ker\D^\pm = H^\pm$, Corollary~\ref{cor:main-eigen} directly implies
\begin{align*}
    N_\eps^+(s) - N_\eps^-(s) = 2(h^+ - h^-) = 2\operatorname{ind}_\C\D^+.
\end{align*}
The final assertion follows from the Atiyah--Singer index theorem for the spin Dirac operator; see~\cite{AtiyahSinger1963Index} and~\cite[Chapter 3]{LawsonMichelsohn1989spin}.
\end{proof}

Therefore, although the chiral Dirac operator on each excised manifold has trivial kernel, the index of the closed Dirac operator is encoded in the distribution of its small eigenvalues on the two sides of zero.
Moreover, this spectral asymmetry is independent of the choice of the admissible weight~$A$ and of the excised submanifold~$Y$, even though the individual eigenvalues depend on both; in particular, we do not require that~$A$ commute with the chirality operator~$G$.
For the doubled spinor bundle used in odd dimensions, the two chiral kernels are isomorphic and hence~$N_\eps^+(s)=N_\eps^-(s)$.

The proof of Theorem~\ref{thm:main-asymptotic} reduces the eigenvalue asymptotics on the excised manifold to a finite-dimensional spectral problem on~$\Eigen(\D,A,\nu)$ in four steps.
First, operator-norm convergence of the compact self-adjoint operators associated with the shifted inverses and the min--max principle establish the preservation of the cluster multiplicity.
Second, we extend each normalized chiral eigenspinor by zero and project it onto~$\Eigen(\D,A,\nu)$ in the weighted inner product; a uniform Fredholm estimate on the weighted orthogonal complement of~$\Eigen(\D,A,\nu)$, together with Green's formula and the chiral boundary condition, controls both the orthogonal remainder and the boundary trace.
Third, Green's formula expresses the eigenvalue shift through a boundary integral whose leading term is determined by $\eps^{q-1}\mathcal L_{\nu,A}$.
The key step is to construct a radially decaying boundary-layer corrector that restores the chiral boundary condition and cancels the leading radial singularity, while estimates for spherical averages in the normal directions compensate for the lack of $C^1$ regularity and serve both to identify the leading term and to control the remainder.
Finally, orthonormalizing the projected eigenspinors enables us to compare the matrix of $\eps^{q-1}\mathcal L_{\nu,A}$ with the diagonal matrix of eigenvalue shifts, and the Courant--Fischer min--max principle establishes the expansion for each eigenvalue in the cluster.

To relate the spinors on~$M$ and those on~$M_\eps$, we write $T_\eps$ for extension of spinors by zero from~$M_\eps$ to~$M$, and $J_\eps$ for restriction of spinors from~$M$ to~$M_\eps$.
Next we consider the convergence of the eigenspinors. Let $\eps_j \searrow 0$ and let $\lambda_j$ be a weighted chiral eigenvalue on $M_{\eps_j}$ with $\lambda_j \to \nu$. We expect the associated eigenspinors to converge in the $L^2$-topology.
\begin{thm}\label{thm:main-spinor}
Let $(M^n,g)$, $G$, $Y$, and $A$ be as in Theorem~\ref{thm:main-asymptotic}. Let $\eps_j\searrow 0$, and suppose~$\varphi_j^{\eps_j}\in\Dom(\D_{\eps_j})$ satisfy
\begin{align*}
\D_{\eps_j}\varphi_j^{\eps_j} = \lambda_j A \varphi_j^{\eps_j},
\qquad
\|\varphi_j^{\eps_j}\|_{L^2_A(M_{\eps_j})} = 1,
\end{align*}
with $\lambda_j\to\nu$ for some $\nu\in\R$.
Then along a subsequence the zero extensions $T_{\eps_j}\varphi_j^{\eps_j}$ converge strongly in both $L^2(M)$ and $L^2_A(M)$ to a spinor $\varphi\in H^1(M,\Sigma_g M)$ satisfying
\begin{align*}
\D \varphi = \nu A \varphi,
\qquad
\|\varphi\|_{L^2_A(M)} = 1.
\end{align*}
In particular, when $\nu=0$, the limit $\varphi$ is a nonzero harmonic spinor on $M$ with $\|\varphi\|_{L^2_A(M)}=1$. For any fixed $k\ge 1$, if $\lambda_j=\lambda_{k+2h^+}^{\eps_j}(A)$ then $\nu=\lambda_k(A)$, while if $\lambda_j=\lambda_{-(k+2h^-)}^{\eps_j}(A)$ then $\nu=\lambda_{-k}(A)$.
\end{thm}


For a distinct weighted closed eigenvalue~$\nu$, since its multiplicity may exceed one, the full sequence of chiral eigenspinors may fail to converge.
To clarify the convergence of eigenspinors, we need to consider all eigenspinors with limits in~$\Eigen(\D,A,\nu)$ along~$\eps_j\to 0^+$.
That is, after passing to a subsequence, the zero-extended chiral eigenspaces associated with~$\lambda_j\to\nu$, as in Theorem~\ref{thm:main-spinor}, converge to a subspace of~$\Eigen(\D,A,\nu)$, whereas convergence of the individual eigenspaces may fail along the full sequence.
It might happen that several weighted chiral eigenvalues converge to the same weighted closed eigenvalue, and these chiral eigenspaces together converge to the corresponding eigenspaces of the limiting weighted closed eigenvalue.
To clarify this cluster phenomenon at the level of eigenspaces, we consider a bounded open interval~$I$ and denote by~$E_\eps(I)\subset L^2(M)$ the span of the zero extensions of all chiral eigenspinors with weighted chiral eigenvalues in~$I$.
Let~$P_{\eps,I}$ and~$P^A_{\eps,I}$ be the~$L^2(M)$- and~$L^2_A(M)$-orthogonal projections onto~$E_\eps(I)$, respectively.
Likewise, let~$P_\nu$ and~$P^A_\nu$ be the corresponding orthogonal projections onto~$\Eigen(\D,A,\nu)$.

\begin{thm}\label{thm:main-proj}
Let $(M^n,g)$, $G$, $Y$, and $A$ be as in Theorem~\ref{thm:main-asymptotic}.
Let $\nu$ be a weighted closed eigenvalue of real multiplicity $m=\dim_\R\Eigen(\D,A,\nu)$, and let $I=(a,b)$ be a bounded open interval containing $\nu$ such that $[a,b]$ contains no other weighted closed eigenvalue.

Then $\rank P_{\eps,I}=\rank P^A_{\eps,I}=m$ for all sufficiently small $\eps>0$.
Moreover, there exists a constant $C_{\nu,A}>0$, independent of~$\eps$, such that
\begin{align}
    \|P_{\eps,I}-P_\nu\|_{\cB(L^2(M))}
    &\le C_{\nu,A}\eps^{(q-1)/2}\sqrt{\tau_\eps},\\
    \|P^A_{\eps,I}-P^A_\nu\|_{\cB(L^2_A(M),L^2(M))}
    &\le C_{\nu,A}\eps^{(q-1)/2}\sqrt{\tau_\eps},
\end{align}
where $\tau_\eps$ is defined in~\eqref{eq:tau-eps}.
In particular, $P^A_{\eps,I}$ converges to $P^A_\nu$ in operator norm on both $L^2_A(M)$ and $L^2(M)$ with the same rate.

When $\nu=0$, although $\ker\D_\eps=\{0\}$, the projections $P_{\eps,I}$ and $P^A_{\eps,I}$ onto the $2h_0$-dimensional space $E_\eps(I)$ converge to the corresponding orthogonal projections onto $\ker\D$ with the above estimates.
\end{thm}

The key estimate in Proposition~\ref{prop:cluster-apriori} controls the $L^2(M)$-distance from each spinor in $E_\eps(I)$ to its orthogonal projections onto $\Eigen(\D,A,\nu)$ in both $L^2(M)$ and $L^2_A(M)$.
Since the two spaces have the same dimension for small~$\eps$, this estimate also controls the distance in the opposite direction.
In passing from the weighted norm to the ordinary $L^2$-norm, we need the equivalence of the two norms only on the fixed space $\Eigen(\D,A,\nu)$.

\medskip

In a related direction, Dahl~\cite{Dahl2008Invertible} proved that a metric with invertible Dirac operator on a closed spin manifold extends over the trace of a surgery of codimension at least three. Ammann, Dahl and Humbert~\cite{Ammann2009Harmonic} proved that, after spin surgery of codimension at least two, one can choose a metric for which the dimension of the Dirac kernel does not increase, and established a quantitative lower bound for the spinorial $\tau$-invariant under surgeries in the same codimension range~\cite{Ammann2009Surgery}.
Dahl and Gro{\ss}e~\cite{Dahl2014InvertibleBoundary} proved a corresponding preservation theorem for boundary handle attachments of codimension at least two, using metrics that are products near the boundary and invertibility on the completion obtained by attaching half-infinite cylinders. Here we keep the metric, spin structure, and weight fixed, remove shrinking tubular neighborhoods, and impose local chiral boundary conditions.

Finally, unlike the classical Laplace argument, which uses the variational principle and the fact that the core submanifold has zero capacity in the ambient manifold, its direct extension to the Dirac spectrum is obstructed by the unboundedness of the Dirac spectrum in both directions of~$\R$, the presence of possibly nontrivial kernels, and the boundary condition.
Moreover, under the chiral boundary condition, zero extensions need not preserve first-order Sobolev regularity and introduce boundary terms with weaker regularity calling for special care.

\medskip

The paper is organized as follows. In Section~\ref{sec:prelim} we review weighted Dirac operators on closed manifolds and on excised manifolds with chiral boundary conditions, and derive a uniform trace estimate along shrinking tubular neighborhoods. Section~\ref{sec:shifts-inverses} introduces the shifted operators $L_{s,\eps}$ and constructs their uniform inverses $R_{s,\eps}$ together with the zero-extended compact operators $\widehat K_{s,\eps}$ on $L^2(M)$. In Section~\ref{sec:eigenvalues} we establish operator-norm convergence of $\widehat R_{s,\eps}$ to $R_s$, estimate the spherical averages along the normal fibres of~$Y$, derive the asymptotic expansion of spectral clusters, determine the signed count of small chiral eigenvalues, and prove Theorem~\ref{thm:main-asymptotic} and Corollary~\ref{cor:main-eigen}. Finally, Section~\ref{sec:projections} establishes compactness of zero-extended eigenspinors and proves Theorems~\ref{thm:main-spinor} and~\ref{thm:main-proj}.
\section{Preliminaries}\label{sec:prelim}
We briefly recall the Dirac operators on a Riemannian spin manifold, the chiral boundary condition, and the weighted Dirac eigenvalues. For details we refer to~\cite{Ginoux2009Dirac,LawsonMichelsohn1989spin} and~\cite{Qiu2025weighted,Shi2026HyperhemiSphericalRadius}.
\subsection{Dirac operators on closed manifolds}\label{subsec:closed-dirac}
Let~$(M^n,g)$ be a closed Riemannian spin manifold with a fixed spin structure.
Let $\mathbb{S}M$ denote the irreducible complex spinor bundle of complex rank~$2^{\lfloor n/2\rfloor}$ over $M$, with spin connection $\snabla^{\mathbb{S}M}$ and Clifford multiplication $\mathrm{c}(\cdot)$.
Following~\cite[Section 3.1]{Shi2026HyperhemiSphericalRadius}, we work throughout on the \emph{graded spinor bundle} $\Sigma_g M$ of complex rank~$2^{\lfloor(n+1)/2\rfloor}$, defined by
\begin{align*}
    \Sigma_g M=
    \begin{cases}
        \mathbb{S}M,  & n \mbox{ even}, \\
        \mathbb{S}M\oplus \mathbb{S}M,  & n \mbox{ odd}.
    \end{cases}
\end{align*}
In odd dimensions its spin connection and Clifford multiplication take the form
\begin{align*}
    \snabla=\snabla^{\mathbb{S}M}\oplus\snabla^{\mathbb{S}M}, & &
    \gamma(X)=\begin{pmatrix}0 & \mathrm{c}(X)\\ \mathrm{c}(X) & 0\end{pmatrix}.
\end{align*}
In either parity, $\Sigma_g M$ carries a Hermitian metric~$h$, a spin connection~$\snabla$, and a Clifford multiplication~$\gamma \colon TM\to\End(\Sigma_g M)$ satisfying the Clifford relation
\begin{align*}
    \gamma(X)\gamma(Y)+\gamma(Y)\gamma(X)= -2g(X,Y)\id_{\Sigma_g M}, \qquad \text{for all }X,Y\in\Gamma(TM).
\end{align*}
Moreover, they are compatible with each other and hence~$(\Sigma_g M, h, \snabla, \gamma)$ is a Dirac bundle in the sense of~\cite[Definition 5.1]{LawsonMichelsohn1989spin}.
For variational problems we will take the real Riemannian structure~$g^s=\operatorname{Re} h$ which is more convenient, and we denote~$\Abracket{\psi,\varphi}=g^s(\psi,\varphi)$ for simplicity.
Then we can define the Dirac operator as the composition of the following maps
\begin{align*}
    \Gamma(\Sigma_g M) \xrightarrow[]{\snabla}\Gamma(T^*M\otimes \Sigma_g M)
    \xrightarrow{\cong} \Gamma(TM\otimes \Sigma_g M)
    \xrightarrow{\gamma} \Gamma(\Sigma_g M).
\end{align*}
In terms of a local orthonormal frame~$(e_i)$, it reads
\begin{align*}
    \D\psi =\sum_{i} \gamma(e_i)\snabla_{e_i} \psi, \qquad \text{for all }\psi\in \Gamma(\Sigma_g M).
\end{align*}
When $n$ is odd, $\D$ takes the off-diagonal form $\begin{pmatrix}0 & \D_{\mathbb{S}M}\\ \D_{\mathbb{S}M} & 0\end{pmatrix}$ on $\mathbb{S}M\oplus\mathbb{S}M$, where $\D_{\mathbb{S}M}$ is the Dirac operator on~$\mathbb{S}M$.
The Dirac operator is self-adjoint on the \emph{real} Hilbert space~$L^2(M,\Sigma_g M)$ provided~$M$ is closed; see e.g.~\cite{Friedrich2000Dirac, Ginoux2009Dirac}, with domain
\begin{align*}
    \Dom\D=H^1(M,\Sigma_g M)
\end{align*}
and has a compact resolvent.
On~$H^1(M,\Sigma_g M)$ we will use the graph norm
\begin{align*}
    \|\psi\|_{H^1(M)}\coloneqq \parenthesis{\|\psi\|_{L^2(M)}^2+ \|\D\psi\|_{L^2(M)}^2}^{1/2}
\end{align*}
which is equivalent to the one defined using~$\snabla\psi$ instead of~$\D\psi$, see~\cite[Chapter~4]{Friedrich2000Dirac}. 

Fix $A\in\cP$.
Since $A\in\cP$ is a bounded fibrewise symmetric endomorphism that is positive definite almost everywhere, its square root $A^{1/2}\in L^\infty(M;\End_\R(\Sigma_g M))$ is well-defined and is also symmetric and positive definite almost everywhere, with~$\|A^{1/2}\|_{L^\infty(M)}=\|A\|_{L^\infty(M)}^{1/2}$.
Let~$\Omega\subseteq M$ be a measurable subset of~$M$.
We define a weighted~$L^2$ space of spinors by
\begin{align*}
L^2_A(\Omega) \coloneqq \bigl\{ \psi \text{ measurable spinor on } \Omega : A^{1/2}\psi \in L^2(\Omega) \bigr\}/\!\sim,
\end{align*}
where $\psi\sim \varphi$ means $A^{1/2}\psi = A^{1/2}\varphi$ almost everywhere. With respect to the inner product
\begin{align*}
(\psi,\varphi)_{L^2_A(\Omega)}
\coloneqq \int_\Omega \langle A^{1/2}\psi, A^{1/2}\varphi \rangle\,\dv_g
= \int_\Omega \langle A\psi, \varphi \rangle\,\dv_g,
\end{align*}
the space $L^2_A(\Omega)$ is a real Hilbert space; the associated norm will be denoted by $\|\psi\|_{L^2_A(\Omega)}$. Note that the inner product~$(\cdot,\cdot)_{L^2_A(\Omega)}$ is positive definite since~$A$ is positive definite almost everywhere. Moreover, the second equality holds because $\langle A^{1/2}\psi, A^{1/2}\varphi \rangle = \langle A\psi, \varphi \rangle$ pointwise almost everywhere.

Note that the natural inclusion~$L^2(\Omega)\hookrightarrow L^2_A(\Omega)$ is continuous and has dense image.
For those~$A\in \cP$ which do not admit a positive lower bound on~$\Omega$, this inclusion is strict.
On the other hand, the map
\begin{align*}
    A^{1/2}\colon L^2_A(\Omega)\to L^2(\Omega),\qquad \psi\mapsto A^{1/2}\psi
\end{align*}
is an isometric isomorphism.
In particular, its inverse
\begin{align*}
    A^{-1/2}:L^2(\Omega)\to L^2_A(\Omega)
\end{align*}
is a well-defined isometry, though the inverse square root $A^{-1/2}$ need not be bounded from $L^2(\Omega)$ to itself.

\medskip
Now, we restrict to~$\Omega=M$ and abbreviate~$L^2(M,\Sigma_g M)$ as~$L^2(M)$, and similarly for Sobolev and weighted~$L^2$ spaces. We consider the weighted Dirac operator~$A^{-1}\D$ on~$L^2_A(M)$ with domain
\begin{align*}
    \Dom(A^{-1}\D)
    \coloneqq \bigl\{\psi \in H^1(M) : A^{-1/2}\D\psi \in L^2(M)\bigr\},
\end{align*}
which need not be all of~$H^1(M)$. Conjugating by the isometry~$A^{1/2}\colon L^2_A(M)\to L^2(M)$, we obtain the operator~$A^{-1/2}\D A^{-1/2}$ on~$L^2(M)$ with domain
\begin{align*}
    \Dom(A^{-1/2}\D A^{-1/2})
    \coloneqq \bigl\{v \in L^2(M) : A^{-1/2}v \in H^1(M),\ A^{-1/2}\D(A^{-1/2}v) \in L^2(M)\bigr\}.
\end{align*}
The spectral properties of the weighted closed eigenvalue problem are summarized as follows.

\begin{lemma}\label{lemma:weighted closed spectra}
(i) For each $A\in\cP$, there exists $s_*>0$ such that $\D+sA$ is invertible for every $0<s<s_*$.

(ii) For any such~$s$, set
\begin{align*}
R_s\coloneqq(\D+sA)^{-1},\qquad K_s\coloneqq A^{1/2}R_sA^{1/2}.
\end{align*}
The operator~$A^{-1}\D$ is self-adjoint in $L^2_A(M)$, with compact resolvent $(\D+sA)^{-1}A$ at~$-s$.
Equivalently, $A^{-1/2}\D A^{-1/2}$ is self-adjoint in~$L^2(M)$, with compact resolvent
\begin{align*}
(A^{-1/2}\D A^{-1/2}+s\id)^{-1}=K_s.
\end{align*}

(iii) The common spectrum of $A^{-1}\D$ and $A^{-1/2}\D A^{-1/2}$ consists entirely of real eigenvalues of finite real multiplicity, has no finite accumulation point, and is unbounded in both directions.

(iv) The weighted eigenspinors can be chosen to form an orthonormal basis of~$L^2_A(M)$.
\end{lemma}

\begin{proof}
(i) We claim that~$\D+sA$ is injective for sufficiently small~$s>0$.
    If not, there would exist~$s_j\searrow 0$,~$\psi_j$ with~$\|\psi_j\|_{L^2}=1$ and
    \begin{align*}
        (\D+s_jA)\psi_j=0.
    \end{align*}
    By the elliptic estimate,
    \begin{align*}
        \|\psi_j\|_{H^1(M)}\leq C\parenthesis{ \|\psi_j\|_{L^2(M)}+\|\D\psi_j\|_{L^2(M)}}
        \leq C(1+s_j \|A\|_{L^\infty})\|\psi_j\|_{L^2(M)}
        \leq C(1+\|A\|_{L^\infty}).
    \end{align*}
    Thus, up to a subsequence,~$\psi_j\to\psi$ strongly in~$L^2(M)$ and~$\D\psi=0$,~$\|\psi\|_{L^2}=1$.
    Then
    \begin{align*}
        0=\int_M \Abracket{\D\psi, \psi_j}\dv_g
        =\int_M \Abracket{\psi,\D\psi_j}\dv_g
        =-\int_M s_j\Abracket{\psi,A\psi_j}\dv_g.
    \end{align*}
    Since~$s_j>0$, we get~$(\psi,A\psi_j)_{L^2}=0$.
    Then passing to the limit, we get~$(\psi,A\psi)_{L^2}=0$, which forces~$\psi\equiv 0$ since~$A>0$ a.e. on $M$. This contradicts~$\|\psi\|_{L^2}=1$.

    The Dirac operator~$\D\colon H^1(M)\to L^2(M)$ is Fredholm of index zero.
    Since~$A$ is symmetric and bounded, the operator~$A\colon H^1(M)\to L^2(M)$ is compact, hence the operator~$\D+sA$ is also Fredholm of index zero, for any finite~$s$.
    By the injectivity from above, we see that~$\D+sA$ is invertible, with inverse
    \begin{align*}
        R_s = (\D+sA)^{-1}\colon L^2(M)\to H^1(M).
    \end{align*}
    Composing with the compact embedding~$H^1(M)\to L^2(M)$, we see that~$R_s\colon L^2(M)\to L^2(M)$ is compact.
    
    (ii) Let $\varphi\in L^2_A(M)$. Since $A\in\cP$, we have
$A\varphi=A^{1/2}(A^{1/2}\varphi)\in L^2(M)$.
By (i), the equation
\begin{align*}
    (\D+sA)\psi=A\varphi
\end{align*}
admits a unique solution $\psi=R_s A\varphi\in H^1(M)$.
Since $H^1(M)\subset L^2_A(M)$, we have
\begin{align*}
    A^{-1/2}\D\psi
    =A^{1/2}(\varphi-s\psi)\in L^2(M).
\end{align*}
Thus $\psi\in\Dom(A^{-1}\D)$ and
$(A^{-1}\D+s\id)\psi=\varphi$.
Conversely, any solution of the latter equation satisfies
$(\D+sA)\psi=A\varphi$ and hence coincides with $R_s A\varphi$.
It follows that $\Dom(A^{-1}\D)=\Ran(R_s A)$ and
\begin{align*}
    (A^{-1}\D+s\id)^{-1}
    =(\D+sA)^{-1}A=R_s\circ A.
\end{align*}

Under the isometric isomorphism
$A^{1/2}\colon L^2_A(M)\to L^2(M)$, the operator
$A^{-1}\D$ corresponds to $A^{-1/2}\D A^{-1/2}$
with domain
\begin{align*}
    \Dom(A^{-1/2}\D A^{-1/2})
    =A^{1/2}\Dom(A^{-1}\D)=\Ran K_s.
\end{align*}
Consequently,
\begin{align*}
    (A^{-1/2}\D A^{-1/2}+s\id)^{-1}
    =A^{1/2}(\D+sA)^{-1}A^{1/2}=K_s.
\end{align*}
Since $R_s$ is compact and self-adjoint by (i),
so is $K_s$.
Moreover, $K_s$ is injective since both $R_s$ and
$A^{1/2}$ are injective.
In particular,
\begin{align*}
    \overline{\Ran K_s}=(\ker K_s)^\perp=L^2(M).
\end{align*}
By the spectral theorem, $K_s^{-1}$ is self-adjoint
on $\Ran K_s$.
Hence
$A^{-1/2}\D A^{-1/2}=K_s^{-1}-s\id$
is self-adjoint in $L^2(M)$, and so is
$A^{-1}\D$ in $L^2_A(M)$.

Finally, the eigenvalues of $K_s$ are real and nonzero,
each of finite multiplicity, with $0$ as their only
accumulation point.
The corresponding eigenspinors can be chosen to form
a complete orthonormal basis of $L^2(M)$.
    
    (iii) Note that
    \begin{align*}
        \D\psi=\lambda A\psi
        \Longleftrightarrow
        A^{-1/2}\D A^{-1/2}(A^{1/2}\psi)=\lambda A^{1/2}\psi.
    \end{align*}
    Here the equivalence follows from the identification of the operator domains in~(ii).
    To avoid possible kernels of~$\D$, for $\lambda\neq -s$, we also have
    \begin{align*}
        \D\psi=\lambda A\psi
        &\Longleftrightarrow (\D+sA)\psi=(\lambda+s)A\psi \\
        &\Longleftrightarrow A^{-1/2}(\D+sA)A^{-1/2}(A^{1/2}\psi)=(\lambda+s) A^{1/2}\psi
        \Longleftrightarrow K_s(A^{1/2}\psi)=\frac{1}{\lambda+s} A^{1/2}\psi.
    \end{align*}
    That is,~$\lambda$ is a weighted closed eigenvalue if and only if~$\frac{1}{\lambda+s}$ is an eigenvalue of~$K_s$.
    In particular,~$\lambda$ is real, has finite multiplicity, and the weighted closed spectrum has no finite accumulation point.

    Since the classical Dirac operator is unbounded both above and below and $sA$ is bounded, the same holds for~$\D+sA$.
As $\D+sA$ has compact resolvent, its inverse~$R_s$ has infinitely many positive and negative eigenvalues.

For any integer~$m \ge 1$, let~$e_1, \dots, e_m \in L^2(M)$ be orthonormal eigenvectors of~$R_s$ with positive eigenvalues.
Since~$A^{1/2}$ is self-adjoint and injective, we have~$\overline{\Ran(A^{1/2})} = (\ker A^{1/2})^\perp= L^2(M)$. Thus we can choose~$v_1, \dots, v_m \in L^2(M)$ such that~$A^{1/2}v_i$ is sufficiently close to~$e_i$ in~$L^2(M)$ for each~$1 \le i \le m$. By the boundedness of~$R_s$, the symmetric matrix
\begin{align*}
    \bigl((K_s v_i, v_j)_{L^2(M)}\bigr)_{i,j=1}^m
    = \bigl((R_s A^{1/2}v_i, A^{1/2}v_j)_{L^2(M)}\bigr)_{i,j=1}^m
\end{align*}
is then sufficiently close to the positive definite diagonal matrix
$\bigl((R_s e_i, e_j)_{L^2(M)}\bigr)_{i,j=1}^m$
and is therefore positive definite.
Hence, by the min--max principle, $K_s$ has at least $m$ positive eigenvalues.
Applying the same argument to $-R_s$ shows that $K_s$ has at least $m$ negative eigenvalues.

Since $m$ is arbitrary and $K_s$ is compact, its eigenvalues $\alpha$ accumulate at~$0$ from both sides.
The relation $\lambda = \alpha^{-1} - s$ therefore implies that the weighted closed eigenvalues are unbounded both above and below.

    (iv) Under $A^{-1/2}$, an orthonormal eigenbasis of $K_s$ becomes one for $A^{-1}\D$ in~$L^2_A(M)$.
\end{proof}

Note that, although the unweighted Dirac spectra on graded spinor bundles are symmetric in any dimension, the weighted closed Dirac spectra may have no symmetry in general.
Take
\begin{align*}
    \sigma(A)\coloneqq \min\braces{\lambda_1(A),-\lambda_{-1}(A),2}>0
\end{align*}
and~$s=\frac{1}{2}\sigma(A)$. Since $-s$ is not a weighted closed eigenvalue, the shifted operator~$\D+sA$ is injective and hence invertible by the index-zero argument above. In this way, we avoid the kernel of~$\D$ if it is nontrivial.

The kernel $\Eigen(\D,A,0)=\ker\D$, whose elements are called \emph{harmonic spinors}, is independent of $A$ and has finite real dimension $2h_0 \coloneqq \dim_\R\ker\D$. We denote by $P_0\colon L^2(M,\Sigma_g M)\to \Eigen(\D,A,0)$ and $P_0^A\colon L^2_A(M,\Sigma_g M)\to \Eigen(\D,A,0)$ the $L^2$- and $L^2_A$-orthogonal projections onto $\Eigen(\D,A,0)$, respectively. When $h_0>0$, we choose an $A$-orthonormal basis $\{\theta_j\}_{j=1}^{2h_0}$ of $\ker\D$, and together with weighted eigenspinors $\{\varphi_k(A)\}_{k\in\bZ\setminus\{0\}}$ we may arrange them via Gram--Schmidt orthogonalization so that
\begin{align*}
\int_M\Abracket{A\varphi_j(A),\varphi_k(A)}\dv_g &= \delta_{jk}, & &\text{for all } j,k\in\bZ\setminus\{0\},\\
\int_M\Abracket{A\theta_j,\theta_k}\dv_g &= \delta_{jk}, & &\text{for all } j,k\in\{1,\dots,2h_0\},\\
\int_M\Abracket{A\varphi_k(A),\theta_j}\dv_g &= 0, & &\text{for all } k\in\bZ\setminus\{0\},\ j\in\{1,\dots,2h_0\}.
\end{align*}
These spinors form a complete orthonormal basis of the weighted space $L^2_A(M,\Sigma_g M)$.
In particular, any $\psi\in L^2_A(M)$ admits a unique expansion
\begin{align*}
\psi = \sum_{k\neq 0} a_k\,\varphi_k(A) + \sum_{j=1}^{2h_0} b_j\,\theta_j.
\end{align*}
When $A=\id_{\Sigma_g M}$, this reduces to the classical eigenspinor expansion, and for any $t\geq 0$, a spinor $\psi$ belongs to the Sobolev space~$H^t(M,\Sigma_g M)$, cf.~\cite{Ammann2009smallest}, if and only if
\begin{align*}
\sum_{k\neq 0}|\lambda_k(\id)|^{2t}|a_k|^2 + \sum_{j=1}^{2h_0}|b_j|^2 < +\infty.
\end{align*}

We also denote the distinct $\ell$-th nonzero weighted closed eigenvalues by $\nu_\ell(A)$ for $\ell\in\bZ\setminus\{0\}$, listed in strictly increasing order.
The associated eigenspace $\Eigen(\D,A,\nu_\ell(A))$ has real dimension $h_\ell \coloneqq \dim_\R\Eigen(\D,A,\nu_\ell(A))$; here we need to take real dimension since the weighted eigenspace may not be a complex vector space.
Let~$P_{\nu_\ell}$ and $P^A_{\nu_\ell}$ denote the $L^2(M)$-orthogonal and $L^2_A(M)$-orthogonal projections onto $\Eigen(\D,A,\nu_\ell(A))$, respectively. Setting~$N_0 \coloneqq 0$ and~$N_\ell \coloneqq \sum_{p=1}^{\ell} h_p$ for~$\ell\ge1$, in terms of the eigenspinors $\{\varphi_k(A)\}$ mentioned above, we have
\begin{align*}
\Eigen(\D,A,\nu_\ell(A)) = \Span\braces{\varphi_{N_{\ell-1}+1}(A),\dots,\varphi_{N_\ell}(A)}, \qquad \ell\ge1.
\end{align*}
For $\ell<0$ the eigenspaces and projections are defined analogously.
\subsection{Dirac operators with the chiral boundary condition}\label{sect:boundary}
Let $Y \subset M$ be a nonempty smooth closed embedded submanifold of codimension $q = \codim_M Y \ge 2$, with normal injectivity radius~$\rho_{_Y} > 0$.
For $0 < \eps < \rho_{_Y}/2$, let~$M_\eps \coloneqq M \setminus U_\eps(Y)$ be the excised manifold as in Section~\ref{sec:Intro}.
The graded Dirac bundle $\Sigma_g M$ restricts to a Dirac bundle on~$M_\eps$.
As in the closed case, we consider sections of $\Sigma_g M|_{M_\eps}$ of Sobolev regularity~$H^1$, and with a slight abuse of notation we denote this space by $H^1(M_\eps, \Sigma_g M)$.

Since $\eps < \rho_{_Y}/2$, the boundary manifold $\p M_\eps$ is smooth and is itself a compact Riemannian spin manifold.
Its Riemannian metric, orientation, and spin structure are canonically induced from those of~$M_\eps$; see~\cite[Chapter~1.4]{Ginoux2009Dirac}.
The restricted spinor bundle $\mathbf{S}_\eps \coloneqq \Sigma_g M|_{\p M_\eps}$ inherits the real fibre inner product $\Abracket{\cdot,\cdot}$ from $\Sigma_g M$.
For the graded spinor bundle $\Sigma_g M$, in both even and odd dimensions $\mathbf{S}_\eps$ is identified, as a Hermitian vector bundle, with two copies $\mathbb{S}(\p M_\eps) \oplus \mathbb{S}(\p M_\eps)$ of the irreducible spinor bundle of $\p M_\eps$.
For every vector field $X$ tangent to $\p M_\eps$, the induced Clifford multiplication and spin connection on $\mathbf{S}_\eps$ are given by
\begin{align*}
    \gamma^{\mathbf{S}_\eps}(X)\psi = \gamma(X)\gamma(\mathbf{n}_\eps)\psi,
    \qquad
    \snabla_X^{\mathbf{S}_\eps}\psi = \snabla_X\psi - \frac{1}{2}\gamma(\II_\eps(X))\gamma(\mathbf{n}_\eps)\psi,
\end{align*}
where $\mathbf{n}_\eps$ is the inward unit normal pointing into~$M_\eps$ and $\II_\eps(X) = -\nabla_X\mathbf{n}_\eps$ is the shape operator.
They satisfy
\begin{align*}
    \snabla_X^{\mathbf{S}_\eps}\bigl(\gamma(\mathbf{n}_\eps)\psi\bigr)
    = \gamma(\mathbf{n}_\eps)\snabla_X^{\mathbf{S}_\eps}\psi.
\end{align*}

On the graded spinor bundle $\Sigma_g M$, a global chirality operator~$G$ exists in every dimension $n \ge 2$: when $n$ is even,~$G$ is given up to sign by Clifford multiplication with the complex volume element $\omega_\C = (\sqrt{-1})^{\lfloor(n+1)/2\rfloor}e_1 \wedge \cdots \wedge e_n$; when $n$ is odd, one takes $G = \begin{pmatrix}\id & 0 \\ 0 & -\id\end{pmatrix}$, or more generally any $G_\theta$ as in~\cite[Section~3.1]{Shi2026HyperhemiSphericalRadius}, on $\mathbb{S}M \oplus \mathbb{S}M$.
In either parity, $G$ is involutive, unitary, parallel, and anticommutes with Clifford multiplication: for all $X \in \Gamma(TM)$ and $\psi,\varphi \in \Gamma(\Sigma_g M)$,
\begin{align*}
    G^2 = \id, \qquad
    \Abracket{G\psi,G\varphi} = \Abracket{\psi,\varphi}, \qquad
    \snabla_X(G\psi) = G\snabla_X\psi, \qquad
    \gamma(X)G = -G\gamma(X),
\end{align*}
and these identities continue to hold on~$M_\eps$.
In particular, $G$ is self-adjoint, namely $G^* = G$, and anticommutes with the Dirac operator, namely $\D G = -G\D$.

The chiral boundary projection on $\p M_\eps$ is defined by
\begin{align*}
    \CHI^+_\eps \coloneqq \tfrac{1}{2}\bigl(\id - \gamma(\mathbf{n}_\eps)G\bigr).
\end{align*}
Since $\gamma(\mathbf{n}_\eps)G$ is a self-adjoint involution on $\mathbf{S}_\eps$, the operator $\CHI^+_\eps$ is a smooth pointwise orthogonal projection; see~\cite{Ginoux2009Dirac}.
Recall the Sobolev trace operator
\begin{align*}
    \operatorname{Tr}_\eps \colon H^1(M_\eps, \Sigma_g M) \longrightarrow H^{1/2}(\p M_\eps, \mathbf{S}_\eps),
    \qquad \psi\mapsto \operatorname{Tr}_\eps\psi \coloneqq  \psi|_{\p M_\eps},
\end{align*}
and set $\operatorname{Tr}_\eps\varphi \coloneqq \operatorname{Tr}_\eps(\varphi|_{M_\eps})$ for global spinors $\varphi \in H^1(M, \Sigma_g M)$.
For all $\psi,\varphi \in H^1(M_\eps, \Sigma_g M)$, Green's formula with the inward unit normal reads
\begin{align}\label{eq:green}
    \int_{M_\eps}\bigl(\Abracket{\D\psi,\varphi} - \Abracket{\psi,\D\varphi}\bigr)\,\dv_g
    = -\int_{\p M_\eps}\Abracket{\gamma(\mathbf{n}_\eps)\operatorname{Tr}_\eps\psi, \operatorname{Tr}_\eps\varphi}\,\dd S_g.
\end{align}
The chiral Dirac operator $\D_\eps$ on $M_\eps$ has domain
\begin{align*}
    \Dom(\D_\eps) \coloneqq \bigl\{\psi \in H^1(M_\eps,\Sigma_g M) : \CHI^+_\eps(\operatorname{Tr}_\eps\psi) = 0 \text{ on } \p M_\eps\bigr\}.
\end{align*}
With the chiral boundary condition, the Dirac operator $\D_\eps$ is elliptic and
self-adjoint,
and its graph norm is equivalent to the $H^1(M_\eps)$-norm.
The compact embedding
$H^1(M_\eps)\hookrightarrow L^2(M_\eps)$
then implies that $\D_\eps$ has compact resolvent.
Its unweighted spectrum is real, discrete, and unbounded
in both directions; see~\cite{BarBallmann2012Boundary,Ginoux2009Dirac}.
Moreover, with the chiral boundary condition, $\D_\eps$ has trivial kernel~\cite[Corollary~3.10]{Chen2019estimates}, that is,
\begin{align*}
    \ker\D_\eps = \{0\}.
\end{align*}
Alternatively, we can also see this by applying Green's formula~\eqref{eq:green} to~$u\in\ker\D_\eps$ and~$Gu$.
Indeed, since~$\D G=-G\D$ and the chiral boundary condition implies~$\gamma(\mathbf{n}_\eps)\Tr_\eps u=-G\Tr_\eps u$, we have
\begin{align*}
    \|\Tr_\eps u\|_{L^2(\p M_\eps)}^2
    =2(\D_\eps u,Gu)_{L^2(M_\eps)}=0.
\end{align*}
Thus the extension of~$u$ by zero to~$M$ belongs to~$H^1(M,\Sigma_g M)$ and is a weakly harmonic spinor on~$M$.
Since it vanishes on the nonempty open subset~$U_\eps(Y)$ of the connected manifold~$M$, the weak unique continuation property for the Dirac operator implies that~$u\equiv0$.

Consequently, $0 \notin \Spect(\D_\eps)$, so $\D_\eps \colon \Dom(\D_\eps) \to L^2(M_\eps)$ is invertible with bounded inverse $\D_\eps^{-1} \colon L^2(M_\eps) \to \Dom(\D_\eps)$.
By the compact embedding $H^1(M_\eps)\hookrightarrow L^2(M_\eps)$, viewed as an operator on $L^2(M_\eps)$, the inverse $\D_\eps^{-1}$ is compact, self-adjoint, and injective.

\medskip

Given~$A \in \cP$, we now examine the spectral properties of the weighted chiral Dirac eigenvalue problem on~$M_\eps$:
\begin{equation}
\left\{
\begin{aligned}
    \D_\eps\varphi^{\eps} &= \lambda^{\eps}A\varphi^{\eps} && \text{in } M_\eps,\\[0.5em]
    \CHI^+_\eps\operatorname{Tr}_\eps\varphi^{\eps} &= 0 && \text{on } \p M_\eps.
\end{aligned}
\right.
\label{eq:bddMAIN}
\end{equation}
We abbreviate $L^2(M_\eps,\Sigma_g M)$ as $L^2(M_\eps)$, and similarly for Sobolev spaces and weighted $L^2$-spaces.
As on the closed manifold~$M$, we consider the weighted chiral Dirac operator $A^{-1}\D_\eps$ on $L^2_A(M_\eps)$ with domain
\begin{align*}
    \Dom(A^{-1}\D_\eps)
    \coloneqq \bigl\{\psi \in \Dom(\D_\eps) : A^{-1/2}\D_\eps\psi \in L^2(M_\eps)\bigr\}.
\end{align*}
Conjugating by the isometry $A^{1/2} \colon L^2_A(M_\eps) \to L^2(M_\eps)$, we obtain the operator $A^{-1/2}\D_\eps A^{-1/2}$ on $L^2(M_\eps)$ with domain
\begin{align*}
    \Dom(A^{-1/2}\D_\eps A^{-1/2})
    \coloneqq \bigl\{v \in L^2(M_\eps) : A^{-1/2}v \in \Dom(\D_\eps),\ A^{-1/2}\D_\eps(A^{-1/2}v) \in L^2(M_\eps)\bigr\}.
\end{align*}
Because $\D_\eps$ is already invertible, the spectral structure of~\eqref{eq:bddMAIN} is governed directly by the compact operator
\begin{align*}
    K_\eps \coloneqq A^{1/2}\D_\eps^{-1}A^{1/2}
    \colon L^2(M_\eps) \to L^2(M_\eps).
\end{align*}
Similar to Lemma~\ref{lemma:weighted closed spectra}, we have the following properties about the weighted chiral spectra.

\begin{lemma}\label{lem:weighted-chiral-spectrum}
For each $0 < \eps < \rho_{_Y}/2$ and each $A \in \cP$, the following hold:
\begin{enumerate}
    \item[(i)] The operator $A^{-1/2}\D_\eps A^{-1/2}$ is self-adjoint on~$L^2(M_\eps)$ with compact inverse
    \begin{align}\label{eq:weighted-chiral-resolvent}
        \bigl(A^{-1/2}\D_\eps A^{-1/2}\bigr)^{-1} = K_\eps.
    \end{align}
    Equivalently, $A^{-1}\D_\eps$ is self-adjoint on~$L^2_A(M_\eps)$ with compact inverse $\D_\eps^{-1}A$.
    \item[(ii)] The weighted chiral eigenvalues of~\eqref{eq:bddMAIN} are real, nonzero, of finite real multiplicity, have no finite accumulation point, and are unbounded in both directions.
    \item[(iii)] The weighted chiral eigenspinors can be chosen to form a complete orthonormal basis of~$L^2_A(M_\eps)$.
\end{enumerate}
\end{lemma}

The proof is analogous to that of Lemma~\ref{lemma:weighted closed spectra}, with $\D_\eps$ in place of~$\D$ and $s = 0$, and is omitted.

\

Counting real multiplicities, we enumerate the weighted chiral eigenvalues as in~\eqref{eq:w-c-eigenvalues}, with corresponding $A$-orthonormal eigenspinors $\varphi_k^\eps(A) \in \Dom(\D_\eps)$ satisfying
\begin{align*}
    \D_\eps\varphi_k^\eps(A) = \lambda_k^\eps(A) A\varphi_k^\eps(A),
    \qquad
    \int_{M_\eps}\Abracket{A\varphi_j^\eps(A),\varphi_k^\eps(A)}\,\dv_g = \delta_{jk},
\end{align*}
for all $j,k \in \bZ \setminus \{0\}$.
We also denote the distinct $\ell$-th weighted chiral eigenvalues by $\nu_\ell^\eps(A)$ for $\ell \in \bZ \setminus \{0\}$, listed in strictly increasing order.
The associated eigenspace $\Eigen(\D_\eps,A,\nu_\ell^\eps(A))$ has real dimension $h_\ell^\eps \coloneqq \dim_\R\Eigen(\D_\eps,A,\nu_\ell^\eps(A))$.
Setting $N_0^\eps\coloneqq 0$ and $N_\ell^\eps \coloneqq \sum_{p=1}^\ell h_p^\eps$ for $\ell \ge 1$, we have
\begin{align}
    \Eigen(\D_\eps,A,\nu_\ell^\eps(A)) &= \Span\braces{\varphi_{N_{\ell-1}^\eps+1}^\eps(A),\dots,\varphi_{N_\ell^\eps}^\eps(A)}, \qquad \ell \geq  1,
\end{align}
while for $\ell < 0$ the eigenspaces are described analogously.

\subsection{Trace estimates along shrinking tubular neighborhoods}

With the tubular radius $r_0 \in (0,\rho_{_Y}/2)$ fixed in Section~\ref{sec:Intro}, we introduce tubular polar coordinates around~$Y$.
Let $\pi \colon S(NY) \to Y$ be the unit normal bundle and
\begin{align*}
    \Phi \colon S(NY) \times [0,r_0] \to \overline{U_{r_0}(Y)}
\end{align*}
be the normal exponential map in polar coordinates $(y,\omega,r)$. On $U_{r_0}(Y)\setminus Y$, the radial distance function~$r$ satisfies $|\nabla r| = 1$ and $\nabla r = \dd\Phi(\p_r)$ by the Gauss lemma; we write $\mathbf{n} \coloneqq \nabla r$ on $U_{r_0}(Y) \setminus Y$, so that $\mathbf{n}|_{\p M_\eps} = \mathbf{n}_\eps$. For each $(y,\omega) \in S(NY)$ and $r \in [0,r_0]$, let $\gamma_{y,\omega}(r) \coloneqq \Phi(y,\omega,r)$ be the unit-speed normal geodesic, and let $\mathsf{P}_{y,\omega}^r \colon (\Sigma_g M)_{\gamma_{y,\omega}(r)} \to (\Sigma_g M)_y$ denote parallel transport along $\gamma_{y,\omega}$ with respect to $\snabla$ back to the base fibre $(\Sigma_g M)_y$. The normal connection $\nabla^\perp$ on $NY$ induces the horizontal--vertical orthogonal decomposition
\begin{align*}
    T_{(y,\omega)}S(NY) \cong T_y Y \oplus T_\omega S(N_y Y).
\end{align*}
If $Y$ is orientable, fix an orientation on~$Y$ with Riemannian volume form~$\dv_Y$, and orient each sphere fibre $S(N_yY)$ so that $\{\omega,e_1,\dots,e_{n-q},v_1,\dots,v_{q-1}\}$ is positively oriented in $T_yM$ whenever $\{e_i\}$ and $\{v_j\}$ are positive bases of~$T_yY$ and $T_\omega S(N_yY)$, respectively.
In this case the volume $(n-1)$-form on $S(NY)$ is given by
\begin{align*}
    \dv_{S(NY)} = \pi^*(\dv_Y) \wedge \dv_{\sph^{q-1}},
\end{align*}
where $\dv_{\sph^{q-1}}$ is the fibre volume form, extended to vanish whenever one of its arguments is horizontal.

If $Y$ is nonorientable, the above orientations and volume forms $\mathrm{dvol}_Y$, $\mathrm{dvol}_{\mathbb{S}^{q-1}}$ are defined locally on orientable open subsets of $Y$. Since reversing the local orientation of $Y$ simultaneously reverses the induced orientation of the sphere fibres, the local wedge product $\pi^*(\dv_Y) \wedge \dv_{\mathbb{S}^{q-1}}$ is independent of the choice of local orientation and hence defines a global $(n-1)$-form $\dv_{S(NY)}$ on $S(NY)$, while $\mathrm{vol}(Y)$ is defined using the Riemannian density on~$Y$. 
In either case, integration over the fibres implies $\mathrm{vol}(S(NY)) = \mathrm{vol}(\mathbb{S}^{q-1})\mathrm{vol}(Y)$. In particular, when $\dim Y = 0$, we take $\dv_Y = 1$ and use counting measure; see~\cite[Chapter 16]{Lee2013SmoothMfld}.

In these polar coordinates, the volume form of~$g$ pulls back to
\begin{align}\label{eq:tubular-density}
    \Phi^*(\dv_g) = \vartheta(y,\omega,r)\,r^{q-1}\,\dd r \wedge \dv_{S(NY)},
\end{align}
for a smooth positive function $\vartheta$ on $S(NY) \times [0,r_0]$ satisfying $\vartheta(y,\omega,0) = 1$, because the differential of the normal exponential map is the identity along the zero section.
By compactness, there exists a constant $C_\vartheta \ge 1$, depending only on the fixed tubular geometry, such that
\begin{align*}
    C_\vartheta^{-1} \le \vartheta \le C_\vartheta, \qquad \text{on } S(NY) \times [0,r_0].
\end{align*}
Each level set $S_t \coloneqq \{r = t\}$ is a smooth closed hypersurface for $0 < t \le r_0$. Setting $\Phi_t \coloneqq \Phi(\cdot,\cdot,t)$ and using the Gauss lemma, we see that
\begin{align}\label{eq:boundary-area-formula}
    \Phi^*g|_{r=t} = \dd r^2 + \Phi_t^*(g|_{S_t}), & &
    \Phi_t^*(\dd S_g) = \vartheta(y,\omega,t)\,t^{q-1}\,\dv_{S(NY)}.
\end{align}
In particular, the volume of the tubular neighborhood can be estimated by
\begin{align}\label{eq:tube-volume}
    \vol(U_\eps(Y))
    \le \frac{C_\vartheta\vol(\sph^{q-1})\vol(Y)}{q}\,\eps^q,
    \qquad \text{for all } 0 < \eps \le r_0.
\end{align}

Within this tubular neighborhood, the following lemma shows that the norm of the trace operator~$\operatorname{Tr}_\eps\colon H^1(M)\to L^2(\p M_\eps)$ is bounded.

\begin{lemma}\label{lem:tube-trace}
For $r_0 \in (0,\rho_{_Y}/2)$, there exists a constant $C_{\mathrm{tr}} > 0$, depending only on $(M,g)$, $Y$, and $r_0$ and independent of $\eps$, such that for every $0 < \eps < r_0/2$ and every $\varphi \in H^1(M,\Sigma_g M)$,
\begin{align}\label{eq:tube-trace}
\|\operatorname{Tr}_\eps\varphi\|_{L^2(\p M_\eps)}^2
    \le C_{\mathrm{tr}}^2\,\tau_\eps\,\|\varphi\|_{H^1(M)}^2. 
\end{align}
\end{lemma}

\begin{proof}
Assume first that $\varphi \in \Gamma(\Sigma_g M)$ is smooth.
Fix $(y,\omega) \in S(NY)$ and define the smooth curve
\begin{align*}
    a_{y,\omega}(r) \coloneqq \mathsf{P}_{y,\omega}^r\bigl(\varphi(\gamma_{y,\omega}(r))\bigr) \in (\Sigma_g M)_y,
    \qquad r \in [0,r_0].
\end{align*}
Since the spin connection $\snabla$ is compatible with $\Abracket{\cdot,\cdot}$, parallel transport $\mathsf{P}_{y,\omega}^r$ is a linear isometry.
Consequently,
\begin{align*}
    |a_{y,\omega}(r)| = \bigl|\varphi(\gamma_{y,\omega}(r))\bigr|,
    \qquad
    a_{y,\omega}'(r) = \mathsf{P}_{y,\omega}^r\bigl(\snabla_{\dot\gamma_{y,\omega}(r)}\varphi(\gamma_{y,\omega}(r))\bigr),
\end{align*}
and since~$\gamma_{y,\omega}$ has unit speed, we have
\begin{align*}
    |a'_{y,\omega}(r)| = |\snabla_{\dot{\gamma}_{y,\omega}(r)} \varphi(\gamma_{y,\omega}(r))| \le |\snabla \varphi(\gamma_{y,\omega}(r))|,
    \qquad \text{for all } r \in [0,r_0].
\end{align*}

Define the Lipschitz cutoff function $\chi \colon [0,r_0] \to [0,1]$ by
\begin{align*}
    \chi(r) \coloneqq
    \begin{cases}
        1, & 0 \le r \le r_0/2,\\[2pt]
        \dfrac{2(r_0-r)}{r_0}, & r_0/2 \le r \le r_0.
    \end{cases}
\end{align*}
Then $|\chi(r)| \le 1$ everywhere on $[0,r_0]$ and $|\chi'(r)| \le 2/r_0$ almost everywhere on $[0,r_0]$.
Set $\tilde a_{y,\omega}(r) \coloneqq \chi(r)a_{y,\omega}(r)$.
Since $a_{y,\omega}$ is smooth, $\tilde a_{y,\omega}$ is absolutely continuous on $[\eps,r_0]$, and for $0 < \eps < r_0/2$ we have $\tilde a_{y,\omega}(\eps) = a_{y,\omega}(\eps)$ and $\tilde a_{y,\omega}(r_0) = 0$.
By the fundamental theorem of calculus,
\begin{align*}
    a_{y,\omega}(\eps)
    = \tilde a_{y,\omega}(\eps) - \tilde a_{y,\omega}(r_0)
    = -\int_\eps^{r_0} \tilde a_{y,\omega}'(r)\,\dd r.
\end{align*}
We rewrite the integrand as $r^{\frac{1-q}{2}} \cdot r^{\frac{q-1}{2}}\tilde a_{y,\omega}'(r)$ and deduce from the Cauchy--Schwarz inequality that
\begin{align*}
    |a_{y,\omega}(\eps)|^2
    = \left|\int_\eps^{r_0} r^{\frac{1-q}{2}} \cdot r^{\frac{q-1}{2}}\tilde a_{y,\omega}'(r)\,\dd r\right|^2
    \le I_q(\eps)\int_\eps^{r_0} |\tilde a_{y,\omega}'(r)|^2\,r^{q-1}\,\dd r,
\end{align*}
where $I_q(\eps) \coloneqq \int_\eps^{r_0} r^{1-q}\,\dd r$.
For almost every $r \in [\eps,r_0]$, we also have
\begin{align*}
    |\tilde a_{y,\omega}'(r)|^2
    = \bigl|\chi(r)a_{y,\omega}'(r) + \chi'(r)a_{y,\omega}(r)\bigr|^2
    \le 2|a_{y,\omega}'(r)|^2 + \frac{8}{r_0^2}|a_{y,\omega}(r)|^2
    \le 2\bigl|\snabla\varphi(\gamma_{y,\omega}(r))\bigr|^2 + \frac{8}{r_0^2}\bigl|\varphi(\gamma_{y,\omega}(r))\bigr|^2.
\end{align*}

We now integrate over $S(NY)$.
Using the volume formulas for $\Phi_\eps^*(\dd S_g)$ and $\Phi^*(\dv_g)$ together with the bounds $C_\vartheta^{-1} \le \vartheta \le C_\vartheta$, we deduce
\begin{align*}
    \|\operatorname{Tr}_\eps\varphi\|_{L^2(\p M_\eps)}^2
    &= \int_{S(NY)} |a_{y,\omega}(\eps)|^2\,\vartheta(y,\omega,\eps)\,\eps^{q-1}\,\dv_{S(NY)}\\
    &\le C_\vartheta\,\eps^{q-1}I_q(\eps)\int_{S(NY)}\int_\eps^{r_0}
      \parenthesis{2\bigl|\snabla\varphi(\gamma_{y,\omega}(r))\bigr|^2
      + \frac{8}{r_0^2}\bigl|\varphi(\gamma_{y,\omega}(r))\bigr|^2}
      r^{q-1}\,\dd r\,\dv_{S(NY)}\\
    &\le C_\vartheta^2\,\eps^{q-1}I_q(\eps)\int_{U_{r_0}(Y)\setminus U_\eps(Y)}
      \parenthesis{2|\snabla\varphi|^2 + \frac{8}{r_0^2}|\varphi|^2}\dv_g\\
    &\le C_\vartheta^2\,\eps^{q-1}I_q(\eps)\parenthesis{2\|\snabla\varphi\|_{L^2(M)}^2 + \frac{8}{r_0^2}\|\varphi\|_{L^2(M)}^2}.
\end{align*}
Evaluating $I_q(\eps)$ explicitly, for $q = 2$ we obtain
\begin{align*}
    \eps^{q-1}I_q(\eps)
    = \eps\int_\eps^{r_0} r^{-1}\,\dd r
    = \eps\log\parenthesis{\frac{r_0}{\eps}}
    \le \eps\bigl(1 + \log(r_0/\eps)\bigr)
    = \tau_\eps,
\end{align*}
while for $q > 2$,
\begin{align*}
    \eps^{q-1}I_q(\eps)
    = \eps^{q-1}\int_\eps^{r_0} r^{1-q}\,\dd r
    = \frac{\eps}{q-2}\parenthesis{1 - \parenthesis{\frac{\eps}{r_0}}^{q-2}}
    \le \frac{\eps}{q-2}
    = \frac{\tau_\eps}{q-2}.
\end{align*}
Since $r_0$ is fixed and the $H^1(M)$ norm is equivalent to $\bigl(\|\varphi\|_{L^2(M)}^2 + \|\snabla\varphi\|_{L^2(M)}^2\bigr)^{1/2}$, we can find~$C_{\mathrm{tr}}^2 > 0$ independent of $\eps$ such that~\eqref{eq:tube-trace} holds for every smooth spinor $\varphi \in \Gamma(\Sigma_g M)$.
The general case follows by a density argument. 
\end{proof}

\begin{rmk}
Estimates depending on the codimension are a general phenomenon in geometric analysis.
In the analysis of the Laplacian spectrum, a similar estimate holds for extensions of functions; see~\cite{Chavel1978SpectraDomain,Chavel1984eigenvalues}.
In our setting, Lemma~\ref{lem:tube-trace} shows that the operator norm of the trace $\operatorname{Tr}_\eps \colon H^1(M) \to L^2(\p M_\eps)$ tends to zero as $\eps \searrow 0$.
\end{rmk}

\section{Shifts and inverses}\label{sec:shifts-inverses}

In this section, we construct the inverse operators of the shifted Dirac operator.
The weighted Dirac eigenvalues, in both closed and chiral cases, will be encoded by such inverses, in a similar manner as before.
In particular, we show that the shifted chiral Dirac operator admits a compact inverse whose dependence on the parameter~$\eps$ can be analyzed quantitatively.

Since we need to compare operators on $M_\eps$ with those on the closed manifold~$M$ frequently, we introduce the zero-extension operator $T_\eps$ and the restriction operator $J_\eps$.
For a measurable spinor $u$ on $M_\eps$ and a measurable spinor $v$ on~$M$, we set
\begin{align*}
    (T_\eps u)(x) \coloneqq
    \begin{cases}
        u(x), & x \in M_\eps,\\
        0, & x \in U_\eps(Y),
    \end{cases}
    \qquad\qquad
    J_\eps v \coloneqq v|_{M_\eps}.
\end{align*}
We use the same symbols $T_\eps$ and $J_\eps$ for the induced maps between $L^2(M_\eps)$ and $L^2(M)$, as well as between $L^2_A(M_\eps)$ and $L^2_A(M)$.
The operators $T_\eps$ and $J_\eps$ are adjoint to each other with respect to both the $L^2$-inner product and the weighted $L^2_A$-inner product, and $T_\eps$ is an isometry for both norms.
Moreover, the fibrewise weight $A^{1/2}$ commutes with both $T_\eps$ and $J_\eps$ whenever defined.

Consider the shifted chiral Dirac operator
\begin{align*}
    L_{s,\eps} \coloneqq \D_\eps + sA, \qquad \Dom(L_{s,\eps}) = \Dom(\D_\eps),
\end{align*}
for small $\eps > 0$, recalling that~$s=\frac{1}{2}\sigma(A)\leq 1$ and $\Lambda \coloneqq \|A\|_{L^\infty(M)}> 0$.
Although~$\D_\eps$ is invertible, the shifted operator~$L_{s,\eps}$ need not be.
We will show that for~$s$ chosen as before and for~$\eps>0$ small,~$L_{s,\eps}$ is invertible.
Then we hope to compare~$L_{s,\eps}$ with~$L_s\coloneqq \D + sA$, after transferring them to a common Hilbert space via~$T_\eps$; that is, we need to compare~$L_s T_\eps$ and~$T_\eps L_{s,\eps}$.

For a general~$u\in\Dom(\D_\eps)$,~$T_\eps u$ need not belong to~$H^1(M)$ but only to~$L^2(M)$, so~$L_{s} T_\eps u\in H^{-1}(M)$ as a distribution:
\begin{align*}
    [L_s T_\eps u, v]\coloneqq (T_\eps u, L_s v)_{L^2(M)}, \quad \forall v\in H^1(M),
\end{align*}
where~$[\cdot,\cdot]$ denotes the duality pairing.
Similarly,~$T_\eps L_{s,\eps} u \in H^{-1}(M)$.


By the following lemma, these two distributions differ by a distribution supported on~$\p M_\eps$ and can be estimated by traces.

\begin{lemma}\label{lem:chiral-trace}
For every $0 < \eps < r_0/2$ and every $u \in \Dom(\D_\eps)$, there exists a distribution $b_\eps[u] \in H^{-1}(M)$ such that
\begin{align}\label{eq:zero-extension}
    L_s T_\eps u = T_\eps L_{s,\eps} u + b_\eps[u], \qquad \text{in } H^{-1}(M).
\end{align}
Moreover, this error distribution is controlled by the boundary trace of~$u$ via
\begin{align}\label{eq:boundary-distribution-bound}
    \|b_\eps[u]\|_{H^{-1}(M)} \le C_{\mathrm{tr}}\sqrt{\tau_\eps}\,\|\operatorname{Tr}_\eps u\|_{L^2(\p M_\eps)},
\end{align}
where $C_{\mathrm{tr}}$ is the constant in Lemma~\ref{lem:tube-trace} and $\tau_\eps$ is defined in~\eqref{eq:tau-eps}.
\end{lemma}

\begin{proof}
For any global test spinor $\varphi \in H^1(M,\Sigma_g M)$, define the boundary error functional $b_\eps[u]$ by
\begin{align*}
    [b_\eps[u], \varphi]
    \coloneqq \int_{\p M_\eps}\Abracket{\gamma(\mathbf{n}_\eps)\operatorname{Tr}_\eps u, \operatorname{Tr}_\eps\varphi}\,\dd S_g.
\end{align*}
By definition of the distributional derivative and Green's formula~\eqref{eq:green},
\begin{align*}
    [\D T_\eps u, \varphi]
    = (u, \D\varphi)_{L^2(M_\eps)}
    = (\D_\eps u, \varphi)_{L^2(M_\eps)} + [b_\eps[u], \varphi]
    = [T_\eps\D_\eps u + b_\eps[u], \varphi].
\end{align*}
By adding $sA T_\eps u$ to both sides, noting that~$A T_\eps u = T_\eps(Au)$,  we get~\eqref{eq:zero-extension}.
Finally, using~\eqref{eq:tube-trace},
\begin{align*}
    \bigl|[b_\eps[u], \varphi]\bigr|
    \le \|\operatorname{Tr}_\eps u\|_{L^2(\p M_\eps)}\|\operatorname{Tr}_\eps\varphi\|_{L^2(\p M_\eps)}
    \le C_{\mathrm{tr}}\sqrt{\tau_\eps}\,\|\operatorname{Tr}_\eps u\|_{L^2(\p M_\eps)}\|\varphi\|_{H^1(M)},
\end{align*}
which proves~\eqref{eq:boundary-distribution-bound}.
\end{proof}

We may extend the domain of~$R_s$ to~$H^{-1}(M)$ by duality, and apply it to~\eqref{eq:zero-extension} to get
\begin{align*}
    \|T_\eps u - R_s T_\eps L_{s,\eps}u\|_{L^2(M)}
    = \|R_s b_\eps[u]\|_{L^2(M)}
    \le C\sqrt{\tau_\eps}\,\|\operatorname{Tr}_\eps u\|_{L^2(\p M_\eps)},
\end{align*}
where $C\coloneqq\|R_s\|_{\cB(H^{-1}(M),L^2(M))}C_{\mathrm{tr}}$.

To close this estimate, we need a bound for the trace of~$u$ on $\p M_\eps$. Moreover, for $u \in \Dom(\D_\eps)$, the boundary condition $\CHI^+_\eps\operatorname{Tr}_\eps u = 0$ is equivalent to $\gamma(\mathbf{n}_\eps)\operatorname{Tr}_\eps u = -G\operatorname{Tr}_\eps u$.
Applying Green's formula~\eqref{eq:green} with $\varphi = Gu$ implies
\begin{align*}
    \|\operatorname{Tr}_\eps u\|_{L^2(\p M_\eps)}^2
    &= 2(\D_\eps u, Gu)_{L^2(M_\eps)}
     = 2\parenthesis{L_{s,\eps} u, Gu}_{L^2(M_\eps)} - 2s\parenthesis{Au, Gu}_{L^2(M_\eps)} \\
    &\leq 2\|L_{s,\eps}u\|_{L^2(M_\eps)} \|u\|_{L^2(M_\eps)} + 2s\Lambda \|u\|_{L^2(M_\eps)}^2 \\
    &\leq \|L_{s,\eps}u\|_{L^2(M_\eps)}^2 + (1+2s\Lambda)\|u\|_{L^2(M_\eps)}^2,
\end{align*}
and hence
\begin{align}\label{eq:trace bound by shifted Dirac}
    \|\operatorname{Tr}_\eps u\|_{L^2(\p M_\eps)} \le \|L_{s,\eps}u\|_{L^2(M_\eps)} + \sqrt{1 + 2s\Lambda}\,\|u\|_{L^2(M_\eps)}.
\end{align}
We can now establish uniform a priori estimates and the existence of the shifted inverse $R_{s,\eps} \coloneqq (\D_\eps + sA)^{-1}$ for all sufficiently small~$\eps$.


\begin{prop}\label{prop:shift-uniform}
There exist $\eps_0 \in (0,r_0/2)$ and a constant $C_s > 0$, independent of $\eps$, such that for every $0 < \eps < \eps_0$,
\begin{align}\label{eq:shift-uniform}
    \|u\|_{L^2(M_\eps)} + \|\operatorname{Tr}_\eps u\|_{L^2(\p M_\eps)}
    \le C_s\|L_{s,\eps}u\|_{L^2(M_\eps)}, \qquad \forall u \in \Dom(\D_\eps).
\end{align}
Consequently, for any $\eps \in(0, \eps_0)$, the shifted operator $L_{s,\eps} = \D_\eps + sA$ admits a bounded, compact, self-adjoint inverse
\begin{align*}
    R_{s,\eps} \colon L^2(M_\eps) \to L^2(M_\eps)
\end{align*}
with $\Ran(R_{s,\eps}) = \Dom(\D_\eps)$ and $\|R_{s,\eps}\|_{\cB(L^2(M_\eps))} \le C_s$.
\end{prop}

\begin{proof}
For any $u \in \Dom(\D_\eps)$, we have
\begin{align*}
    T_\eps u = R_s L_s T_\eps u
    = R_s T_\eps L_{s,\eps}u + R_s b_\eps[u] \in L^2(M)
\end{align*}
thanks to~\eqref{eq:zero-extension}.
It follows that
\begin{align*}
    \|u\|_{L^2(M_\eps)}
    &\le \|R_s\|_{\cB(L^2(M))}\|L_{s,\eps}u\|_{L^2(M_\eps)}
       + C\sqrt{\tau_\eps}\,\|\operatorname{Tr}_\eps u\|_{L^2(\p M_\eps)}\\
    &\le \bigl(\|R_s\|_{\cB(L^2(M))} + C\sqrt{\tau_\eps}\bigr)\|L_{s,\eps}u\|_{L^2(M_\eps)}
       + C\sqrt{1 + 2s\Lambda}\,\sqrt{\tau_\eps}\,\|u\|_{L^2(M_\eps)},
\end{align*}
where $C \coloneqq \|R_s\|_{\cB(H^{-1}(M),L^2(M))}C_{\mathrm{tr}}$.

Choose $\eps_0 \in (0,r_0/2)$ small enough such that $\tau_\eps \le 1$ and $C\sqrt{1 + 2s\Lambda}\,\sqrt{\tau_\eps} \le 1/2$ for all $0 < \eps < \eps_0$.
Then the last term can be absorbed by the left-hand side, and we get
\begin{align*}
    \|u\|_{L^2(M_\eps)} \le 2\bigl(\|R_s\|_{\cB(L^2(M))} + C\bigr)\|L_{s,\eps}u\|_{L^2(M_\eps)}.
\end{align*}
Combining this with the shifted trace bound~\eqref{eq:trace bound by shifted Dirac}, we get~\eqref{eq:shift-uniform} with a constant $C_s$ independent of~$\eps$.

Since $A$ is bounded on $L^2(M_\eps)$ and $\Dom(\D_\eps)$ embeds compactly into $L^2(M_\eps)$, $sA$ is a  $\D_\eps$-compact symmetric perturbation; hence the self-adjoint operator $L_{s,\eps}$ is also Fredholm of index zero. Moreover,~\eqref{eq:shift-uniform} shows that it is injective.
Thus it has a self-adjoint inverse $R_{s,\eps} \colon L^2(M_\eps) \to L^2(M_\eps)$ with $\Ran(R_{s,\eps}) = \Dom(\D_\eps)$ and $\|R_{s,\eps}\|_{\cB\left(L^2(M_\eps)\right)} \le C_s$. The same compact embedding shows that $R_{s,\eps}$ is compact.
\end{proof}

Analogously to the closed case, we define the compact self-adjoint operator
\begin{align}
    K_{s,\eps}\coloneqq A^{1/2}R_{s,\eps}A^{1/2}
    \colon L^2(M_\eps)\longrightarrow L^2(M_\eps).
\end{align}
To compare $R_{s,\eps}$ and $K_{s,\eps}$ with their closed counterparts $R_s$ and $K_s$, respectively, we extend both operators to $L^2(M)$ by setting
\begin{align}
    \widehat R_{s,\eps}\coloneqq T_\eps R_{s,\eps}J_\eps,
    \qquad
    \widehat K_{s,\eps}\coloneqq T_\eps K_{s,\eps}J_\eps.
\end{align}
Since $A^{1/2}$ commutes with both $T_\eps$ and $J_\eps$, we have
\begin{align}
    \widehat K_{s,\eps}=A^{1/2}\widehat R_{s,\eps}A^{1/2}.
\end{align}

Although both $R_{s,\eps}$ and $K_{s,\eps}$ are injective on $L^2(M_\eps)$, their zero extensions $\widehat R_{s,\eps}$ and $\widehat K_{s,\eps}$ vanish on spinors supported in~$U_\eps(Y)$.
Let~$\one_{U_\eps(Y)}$ denote the characteristic function of $U_\eps(Y)$, and let $Q_\eps \colon L^2(M) \to L^2(M)$ be the $L^2(M)$-orthogonal projection onto $L^2(U_\eps(Y))$ defined by $Q_\eps\psi \coloneqq \one_{U_\eps(Y)}\psi$.

\begin{prop}\label{prop:chiral-kernel}
For every $0 < \eps < \eps_0$, we have $\ker\widehat R_{s,\eps} = \ker \widehat K_{s,\eps} = L^2(U_\eps(Y))$, and $Q_\eps \to 0$ strongly on $L^2(M)$ as $\eps \searrow 0$.
Moreover, there exists a constant $C > 0$, independent of $\eps$, such that
\begin{align*}
    \|Q_\eps\|_{\cB(H^1(M),L^2(M))} \le C\sqrt{\eps\tau_\eps},
    \qquad \text{for all } 0 < \eps < \eps_0.
\end{align*}
\end{prop}

\begin{proof}
Because $T_\eps$, $R_{s,\eps}$ and $A^{1/2}$ are injective on $L^2(M_\eps)$,
\begin{align*}
    \widehat R_{s,\eps}v = 0
    \Longleftrightarrow
    \widehat K_{s,\eps}v = 0
    \Longleftrightarrow
    J_\eps v = 0
    \Longleftrightarrow
    \spt(v)\subset \overline{U_\eps(Y)}.
\end{align*}
This identifies $\ker\widehat R_{s,\eps} = \ker \widehat K_{s,\eps}$ with the subspace $L^2(U_\eps(Y)) \subset L^2(M)$ embedded by zero extension.

Since $|\nabla r| = 1$ on $U_\eps(Y) \setminus Y$ and $Y$ has measure zero, the coarea formula and~\eqref{eq:tube-trace} imply that for every smooth spinor $\varphi \in \Gamma(\Sigma_g M)$,
\begin{align*}
    \|Q_\eps\varphi\|_{L^2(M)}^2
    = \int_{U_\eps(Y)} |\varphi|^2\,\dv_g
    = \int_0^\eps \|\Tr_t\varphi\|_{L^2(\p M_t)}^2\,\dd t
    \le C_{\mathrm{tr}}^2\|\varphi\|_{H^1(M)}^2\int_0^\eps \tau_t\,\dd t.
\end{align*}
For $q > 2$, we have $\tau_t = t$, so
\begin{align*}
    \int_0^\eps \tau_t\,\dd t = \frac{1}{2}\eps^2 \le \eps\tau_\eps.
\end{align*}
For $q = 2$, integration by parts produces
\begin{align}
    \int_0^\eps \tau_t\,\dd t
    = \int_0^\eps t\bigl(1+\log(r_0/t)\bigr)\,\dd t
    = \frac12\eps\tau_\eps+\frac14\eps^2
    \le \frac34\eps\tau_\eps,
\end{align}
where we have used $\lim_{t\searrow 0}t^2\log(r_0/t)=0$ and $\eps\le\tau_\eps$.
In both cases, $\|Q_\eps\varphi\|_{L^2(M)} \le C_{\mathrm{tr}}\sqrt{\eps\tau_\eps}\,\|\varphi\|_{H^1(M)}$ for all $\varphi \in \Gamma(\Sigma_g M)$.
By density of $\Gamma(\Sigma_g M)$ in $H^1(M,\Sigma_g M)$ and continuity of $Q_\eps \colon H^1(M) \to L^2(M)$, this bound extends to all $\varphi \in H^1(M,\Sigma_g M)$, whence $\|Q_\eps\|_{\cB(H^1(M),L^2(M))} \le C_{\mathrm{tr}}\sqrt{\eps\tau_\eps} \to 0$ as $\eps \searrow 0$.
Finally, because $\|Q_\eps\|_{\cB(L^2(M))} \le 1$ for all $\eps$ and $H^1(M,\Sigma_g M)$ is dense in $L^2(M)$, it follows that $Q_\eps \to 0$ strongly on $L^2(M)$ as $\eps \searrow 0$.
\end{proof}

Finally, we show that the nonzero part of the spectrum of~$\widehat K_{s,\eps}$ on~$L^2(M)$ corresponds, via $\lambda = \alpha^{-1}-s$, to the weighted chiral eigenvalues of~\eqref{eq:bddMAIN}, counting multiplicities.

\begin{prop}\label{prop:chiral-isospectral}
For every $0 < \eps < \eps_0$, the operator $\widehat K_{s,\eps}$ is compact and self-adjoint on~$L^2(M)$.
For every $\alpha \neq 0$ and $\lambda \coloneqq \alpha^{-1} - s$, the maps
\begin{align*}
\begin{aligned}
    \Psi_1 &\colon \Eigen(\D_\eps,A,\lambda) \longrightarrow \ker(\widehat K_{s,\eps} - \alpha\id), & u &\longmapsto A^{1/2}T_\eps u,\\
    \Psi_2 &\colon \ker(\widehat K_{s,\eps} - \alpha\id) \longrightarrow \Eigen(\D_\eps,A,\lambda), & v &\longmapsto \alpha^{-1}R_{s,\eps}J_\eps A^{1/2}v,
\end{aligned}
\end{align*}
are isometric isomorphisms between $\Eigen(\D_\eps,A,\lambda)$ and $\ker(\widehat K_{s,\eps} - \alpha\id)$, which are inverses to each other.

Consequently, $\alpha \mapsto \alpha^{-1} - s$ is a multiplicity-preserving bijection between the nonzero eigenvalues of $\widehat K_{s,\eps}$ and the weighted chiral eigenvalues of~\eqref{eq:bddMAIN}.
\end{prop}

\begin{proof}
We only need to pay attention to the isometry property: for all $u_1,u_2 \in \Eigen(\D_\eps,A,\lambda)$,
\begin{align*}
    \bigl(\Psi_1(u_1),\Psi_1(u_2)\bigr)_{L^2(M)}
    = \bigl(T_\eps A^{1/2}u_1, T_\eps A^{1/2}u_2\bigr)_{L^2(M)}
    = \int_{M_\eps}\Abracket{Au_1,u_2}\,\dv_g
    = (u_1,u_2)_{L^2_A(M_\eps)}.
\end{align*}
Hence $\Psi_1$ is isometric, and so is~$\Psi_2$.
\end{proof}

\begin{rmk}\label{rmk:kernel-as-eps-to-0}
As noted above, the chiral Dirac operator satisfies $\ker\D_\eps = \{0\}$ for every $0 < \eps < \rho_{_Y}/2$, regardless of whether the closed manifold $M$ carries harmonic spinors.
Meanwhile, by Propositions~\ref{prop:chiral-kernel} and~\ref{prop:chiral-isospectral}, for $0 < \eps < \eps_0$, under the orthogonal decomposition $L^2(M) = L^2(M_\eps) \oplus L^2(U_\eps(Y))$, we have
\begin{align}
    \widehat R_{s,\eps} = R_{s,\eps} \oplus 0, \qquad \mbox{and}\qquad \widehat K_{s,\eps} = K_{s,\eps} \oplus 0,
\end{align}
which induces the common kernel $\ker \widehat K_{s,\eps} = \ker \widehat R_{s,\eps} = L^2(U_\eps(Y))$ and preserves all nonzero eigenvalues with multiplicities.
The eigenvalue $\alpha = 0$ of~$\widehat K_{s,\eps}$ has no finite counterpart under $\alpha = (\lambda + s)^{-1}$. Weighted chiral eigenvalues converging to~$0$ correspond to eigenvalues of~$\widehat K_{s,\eps}$ converging to~$1/s$.
\end{rmk}

\section{Asymptotic expansion and convergence of weighted eigenvalues}\label{sec:eigenvalues}
We have identified the weighted closed eigenvalues and weighted chiral eigenvalues with the nonzero eigenvalues of the compact self-adjoint operators $K_s = A^{1/2}R_s A^{1/2}$ and $\widehat K_{s,\eps} = A^{1/2}\widehat R_{s,\eps}A^{1/2}$ acting on the common real Hilbert space $L^2(M,\Sigma_g M)$, respectively.
We first compare the shifted inverses and derive estimates for the weighted chiral eigenvalues and eigenspinors in a fixed spectral cluster.
We then use spherical averages along the normal fibres of~$Y$ to identify the leading term in the asymptotic expansion and prove Theorem~\ref{thm:main-asymptotic}.
Finally, we determine the signs of the small weighted chiral eigenvalues and deduce Corollary~\ref{cor:main-eigen}.

\subsection{Estimates for spectral clusters}
The following lemma compares the boundary traces of the solutions of the two shifted equations with the same right-hand side on $M_\eps$.
This comparison will also be used to estimate the traces of the weighted chiral eigenspinors.

\begin{lemma}\label{lem:shift-comparison}
After decreasing $\eps_0$ in Proposition~\ref{prop:shift-uniform} if necessary, there exists a constant $C>0$, independent of~$\eps$, such that for all $0<\eps<\eps_0$ and $f\in L^2(M_\eps)$,
\begin{align}\label{eq:trace-comparison}
    \|\Tr_\eps R_{s,\eps}f\|_{L^2(\p M_\eps)}
    &\le C\|\Tr_\eps R_sT_\eps f\|_{L^2(\p M_\eps)},\\
    \|(T_\eps R_{s,\eps}-R_sT_\eps)f\|_{L^2(M)}
    &\le C\sqrt{\tau_\eps}\,\|\Tr_\eps R_sT_\eps f\|_{L^2(\p M_\eps)}.\label{eq:solution-comparison}
\end{align}
\end{lemma}

\begin{proof}
Since $L_{s,\eps}R_{s,\eps}f=f$ and $L_sR_sT_\eps f=T_\eps f$, Lemma~\ref{lem:chiral-trace} implies
\begin{align}\label{eq:shift-comparison}
    \|(T_\eps R_{s,\eps}-R_sT_\eps)f\|_{L^2(M)}
    =\|R_s b_\eps[R_{s,\eps}f]\|_{L^2(M)}
    \le C\sqrt{\tau_\eps}\,\|\Tr_\eps R_{s,\eps}f\|_{L^2(\p M_\eps)}.
\end{align}
To estimate the boundary trace, observe that $(T_\eps R_{s,\eps}-R_sT_\eps)f$ belongs to $H^1$ on each side of $\p M_\eps$ and satisfies
\begin{align}
    (\D+sA)(T_\eps R_{s,\eps}-R_sT_\eps)f=0
    \qquad\text{in }M\setminus\p M_\eps.
\end{align}
We apply Green's formula~\eqref{eq:green} to this difference and its image under $G$ on $M_\eps$ and $U_\eps(Y)$ separately.
Since the inward unit normals are opposite, the terms quadratic in $\Tr_\eps R_sT_\eps f$ cancel upon addition.
Moreover, $\gamma(\mathbf{n}_\eps)G$ is self-adjoint and fixes $\Tr_\eps R_{s,\eps}f$ by the chiral boundary condition.
Using $\D G=-G\D$, we thus obtain
\begin{align}
    \frac12\|\Tr_\eps R_{s,\eps}f\|_{L^2(\p M_\eps)}^2
    &=(\Tr_\eps R_{s,\eps}f,\Tr_\eps R_sT_\eps f)_{L^2(\p M_\eps)}
     -s\bigl(A(T_\eps R_{s,\eps}-R_sT_\eps)f,G(T_\eps R_{s,\eps}-R_sT_\eps)f\bigr)_{L^2(M)}\\
    & \le\|\Tr_\eps R_{s,\eps}f\|_{L^2(\p M_\eps)}\,\|\Tr_\eps R_sT_\eps f\|_{L^2(\p M_\eps)}
    +C\tau_\eps\|\Tr_\eps R_{s,\eps}f\|_{L^2(\p M_\eps)}^2,
\end{align}
where in the last step we used~\eqref{eq:shift-comparison}.
Since $\tau_\eps\to0$ as $\eps\searrow0$, we can absorb the last term into the left-hand side and obtain~\eqref{eq:trace-comparison}.
Combining~\eqref{eq:trace-comparison} with~\eqref{eq:shift-comparison} proves~\eqref{eq:solution-comparison}.
\end{proof}

\begin{prop}\label{prop:shift-norm}
There exists a constant $C>0$, independent of~$\eps$, such that for all $0<\eps<\eps_0$,
\begin{align}\label{eq:shift-norm}
    \|\widehat R_{s,\eps}-R_s\|_{\cB(L^2(M))}\le C\tau_\eps,
\end{align}
where $\tau_\eps$ is defined in~\eqref{eq:tau-eps}.
\end{prop}

\begin{proof}
For every $f\in L^2(M_\eps)$, estimate~\eqref{eq:solution-comparison} in Lemma~\ref{lem:shift-comparison} and the trace estimate in Lemma~\ref{lem:tube-trace} imply
\begin{align}
    \|(T_\eps R_{s,\eps}-R_sT_\eps)f\|_{L^2(M)}
    &\le C\sqrt{\tau_\eps}\,\|\Tr_\eps R_sT_\eps f\|_{L^2(\p M_\eps)}
    \le C\tau_\eps\|f\|_{L^2(M_\eps)}.
\end{align}
Since $T_\eps J_\eps=\id-Q_\eps$, we have
\begin{align}
    \widehat R_{s,\eps}-R_s=(T_\eps R_{s,\eps}-R_sT_\eps)J_\eps-R_sQ_\eps.
\end{align}
By self-adjointness and Proposition~\ref{prop:chiral-kernel},
\begin{align}
    \|R_sQ_\eps\|_{\cB(L^2(M))}
    =\|Q_\eps R_s\|_{\cB(L^2(M))}
    \le C\sqrt{\eps\tau_\eps}\le C\tau_\eps,
\end{align}
which proves~\eqref{eq:shift-norm}.
\end{proof}

Consequently, for~$K_s = A^{1/2} R_s A^{1/2}$ and $\widehat K_{s,\eps} = A^{1/2}\widehat R_{s,\eps} A^{1/2}$ on $L^2(M,\Sigma_g M)$, Proposition~\ref{prop:shift-norm} implies
\begin{align*}
    \|\widehat K_{s,\eps} - K_s\|_{\cB(L^2(M))}
    \le \Lambda\|\widehat R_{s,\eps} - R_s\|_{\cB(L^2(M))}
    \le C\Lambda\tau_\eps
    \longrightarrow 0, \quad\text{as }\eps \searrow 0.
\end{align*}
Since both~$\widehat K_{s,\eps}$ and~$K_s$ are compact and self-adjoint, this estimate also bounds the difference of their eigenvalues.

\medskip

In general, let~$K$ be a compact self-adjoint operator on a Hilbert space~$\mathcal{H}$, with infinitely many positive and infinitely many negative eigenvalues, counted with real multiplicities, arranged as 
\begin{align}
    \alpha_{-1}(K) \leq \alpha_{-2}(K) \le \cdots < 0 < \cdots \leq \alpha_2(K) \leq \alpha_1(K),
\end{align}
and~$0$ may or may not be in the spectrum. 
By the min--max principle for compact self-adjoint operators, for every~$j \ge 1$ these eigenvalues can be characterized by
\begin{align*}
    \alpha_j(K) = \sup_{\substack{V \subset \mathcal{H}\\ \dim_\R V = j}}\ \inf_{\substack{v \in V\\ \|v\|_{\mathcal{H}} = 1}}(K v, v)_{\mathcal{H}},
    \qquad
    -\alpha_{-j}(K) = \sup_{\substack{V \subset \mathcal{H}\\ \dim_\R V = j}}\ \inf_{\substack{v \in V\\ \|v\|_{\mathcal{H}} = 1}}(-K v, v)_{\mathcal{H}}.
\end{align*}

\medskip

In our case, denote the nonzero eigenvalues of~$K_s$ and~$\widehat K_{s,\eps}$ by
\begin{align*}
    \alpha_j^0 \coloneqq \alpha_j(K_s), \qquad \mbox{ and } \qquad
    \alpha_j^\eps \coloneqq \alpha_j(\widehat K_{s,\eps}),
\end{align*}
for all $j \in \bZ \setminus \{0\}$.
Then by the min--max principle for compact self-adjoint operators,
\begin{align}\label{sp:ordered-comparison}
    |\alpha_j^\eps - \alpha_j^0| \leq \|\widehat K_{s,\eps} - K_s\|_{\cB(L^2(M))} \le C\tau_\eps.
\end{align}
Since~$\tau_\eps\to 0$ as~$\eps\searrow 0$, this essentially implies the convergence of the weighted eigenvalues.
We next make this more explicit and refine the estimates.
\begin{prop}\label{prop:cluster-apriori}
Let $\nu\in\R$ be a weighted closed eigenvalue of real multiplicity $m$, let~$I=(a,b)$ be a bounded open interval containing $\nu$ such that $[a,b]$ contains no other weighted closed eigenvalue, and set~$\delta_\eps\coloneqq\eps^{(q-1)/2}\sqrt{\tau_\eps}$. 
There exist~$\eps_I\in(0,\eps_0]$ and $C>0$, independent of $\eps$, such that for every $0<\eps<\eps_I$ the following hold.
\begin{enumerate}
    \item[(i)] The interval $I$ contains exactly $m$ weighted chiral eigenvalues, counted with real multiplicity, each satisfying $|\lambda-\nu|\le C\eps^{q-1}$.
    \item[(ii)] For every $\psi\in E_\eps(I)$,
    \begin{align}
        \|\psi-P_\nu\psi\|_{L^2(M)}
        \le \|\psi-P_\nu^A\psi\|_{L^2(M)}
        \le C\delta_\eps\|\psi\|_{L^2_A(M)}.
    \end{align}
\end{enumerate}
\end{prop}

\begin{proof}
We first count the weighted chiral eigenvalues in~$I$.
By Proposition~\ref{prop:chiral-isospectral}, this amounts to counting the indices~$j$ for which $(\alpha_j^\eps)^{-1}-s\in I$.
For each such index, the comparison~\eqref{sp:ordered-comparison} implies
\begin{align}
    |\alpha_j^0|\ge |\alpha_j^\eps|-C\tau_\eps
    \ge \frac{1}{\max\{|a+s|,|b+s|\}}-C\tau_\eps.
\end{align}
Since $\tau_\eps\to 0$ and $K_s$ is compact, all such indices belong to a fixed finite set for sufficiently small~$\eps$, on which $(\alpha_j^\eps)^{-1}-s$ converges uniformly to $(\alpha_j^0)^{-1}-s$.
Because $\nu$ is the only weighted closed eigenvalue in~$[a,b]$ and lies in the interior of~$I$, for small~$\eps$ precisely those indices with $(\alpha_j^0)^{-1}-s=\nu$ contribute to the count.
By Lemma~\ref{lemma:weighted closed spectra}, there are exactly $m$ such indices.

Let $\lambda\in I$ be a weighted chiral eigenvalue with an $L^2_A(M_\eps)$-normalized eigenspinor~$u$, and set~$\varphi\coloneqq P_\nu^A T_\eps u$. Then
\begin{align}
    T_\eps u -\varphi = (\id-P_\nu^A)T_\eps u,
\end{align}
which can be estimated in terms of~$\Tr_\eps u$ as follows.
Since the $L^2(M)$- and $L^2_A(M)$-norms are equivalent on the finite-dimensional space $\Eigen(\D,A,\nu)$, the projection $P_\nu^A$ is bounded on~$L^2(M)$.
Moreover, $R_sA$ is symmetric with respect to the $L^2_A(M)$-inner product and acts on $\Eigen(\D,A,\nu)$ as multiplication by $(\nu+s)^{-1}$, so $R_sA$ commutes with~$P_\nu^A$.
We claim that on the closed subspace $\{\xi\in L^2(M)\mid P_\nu^A\xi=0\}$,
\begin{align}\label{eq:cluster-complement}
    \|\xi\|_{L^2(M)}
    \le C\|\xi-(\lambda+s)R_sA\xi\|_{L^2(M)},
    \qquad \lambda\in[a,b].
\end{align}
Suppose to the contrary that~\eqref{eq:cluster-complement} fails.
Then there exist $\lambda_j\to\lambda_*\in[a,b]$ and spinors $\xi_j$ such that
\begin{align}
    P_\nu^A\xi_j=0,\qquad \|\xi_j\|_{L^2(M)}=1,\qquad
    \xi_j-(\lambda_j+s)R_sA\xi_j\longrightarrow 0\quad\text{in }L^2(M).
\end{align}
By compactness of $R_sA$, a subsequence of $\{\xi_j\}$ converges strongly in $L^2(M)$ to a unit spinor~$\xi$ satisfying $\xi=(\lambda_*+s)R_sA\xi$.
Thus $\xi\in H^1(M)$ and $\D\xi=\lambda_*A\xi$.
Since $\lambda_*\in[a,b]$, we must have $\lambda_*=\nu$, which contradicts $P_\nu^A\xi=0$.
Applying $(\id-P_\nu^A)R_s$ to~\eqref{eq:zero-extension}, we obtain
\begin{align}
    \bigl(\id-(\lambda+s)R_sA\bigr)(T_\eps u-\varphi)
    =(\id-P_\nu^A)R_s b_\eps[u].
\end{align}
Since $R_s\colon H^{-1}(M)\to L^2(M)$ is bounded, combining~\eqref{eq:cluster-complement} with~\eqref{eq:boundary-distribution-bound} we have the desired estimate
\begin{align}\label{eq:cluster-distance-trace}
    \|T_\eps u-\varphi\|_{L^2(M)}
    \le C\sqrt{\tau_\eps}\,\|\Tr_\eps u\|_{L^2(\p M_\eps)}.
\end{align}

To bound $\|\Tr_\eps u\|_{L^2(\p M_\eps)}$, we control the boundary trace of the projected component~$\varphi$ via the regularity of weighted closed eigenspinors.
Fix $p>2n$ and set $\beta\coloneqq 1-n/p$.
Since $\Eigen(\D,A,\nu)$ is finite-dimensional, elliptic regularity and Sobolev embedding imply that for every $\xi\in\Eigen(\D,A,\nu)$,
\begin{align}\label{eq:closed-elliptic}
    \|\xi\|_{W^{1,p}(M)}+\|\xi\|_{C^{0,\beta}(M)}+\|\D\xi\|_{L^\infty(M)}
    \le C_p\|\xi\|_{L^2_A(M)}.
\end{align}
In particular, by the area formula~\eqref{eq:boundary-area-formula},
\begin{align}\label{eq:closed-eigen-trace}
    \|\Tr_\eps\xi\|_{L^2(\p M_\eps)}
    \le \vol(\p M_\eps)^{1/2}\|\xi\|_{L^\infty(M)}
    \le C\eps^{(q-1)/2}\|\xi\|_{L^2_A(M)}.
\end{align}
Since $u=(\lambda+s)R_{s,\eps}(Au)$, we may apply~\eqref{eq:trace-comparison} to $f=(\lambda+s)Au$.
Using $R_sA\varphi=(\nu+s)^{-1}\varphi$, $\|\varphi\|_{L^2_A(M)}\le 1$, and~\eqref{eq:closed-eigen-trace} for the projected component, together with Lemma~\ref{lem:tube-trace} and the boundedness of $R_sA\colon L^2(M)\to H^1(M)$ for the orthogonal component, we deduce
\begin{align}
    \|\Tr_\eps u\|_{L^2(\p M_\eps)}
    &\le C|\lambda+s|\,\|\Tr_\eps R_sA T_\eps u\|_{L^2(\p M_\eps)}\\
    &\le C\|\Tr_\eps\varphi\|_{L^2(\p M_\eps)}
       +C\|\Tr_\eps R_sA(T_\eps u-\varphi)\|_{L^2(\p M_\eps)}\\
    &\le C\eps^{(q-1)/2}+C\sqrt{\tau_\eps}\,\|T_\eps u-\varphi\|_{L^2(M)}\\
    &\le C\eps^{(q-1)/2}+C\tau_\eps\|\Tr_\eps u\|_{L^2(\p M_\eps)},
\end{align}
where the last step follows from~\eqref{eq:cluster-distance-trace}.
For sufficiently small~$\eps$, absorbing the last term into the left-hand side and substituting back into~\eqref{eq:cluster-distance-trace}, we obtain
\begin{align}\label{eq:cluster-trace-distance}
    \|\Tr_\eps u\|_{L^2(\p M_\eps)}\le C\eps^{(q-1)/2},
    \qquad
    \|T_\eps u-\varphi\|_{L^2(M)}\le C\delta_\eps.
\end{align}

We now deduce the eigenvalue bound in~(i) and the subspace estimate in~(ii).
Since $T_\eps u-\varphi$ is $L^2_A(M)$-orthogonal to $\Eigen(\D,A,\nu)$, Green's formula~\eqref{eq:green} and the chiral boundary condition imply
\begin{align}\label{eq:cluster-pairing}
    (\lambda-\nu)(\varphi,\psi)_{L^2_A(M)}
    =\int_{\p M_\eps}\Abracket{Gu,\psi}\,\dd S_g,
    \qquad \psi\in\Eigen(\D,A,\nu).
\end{align}
Because $\|T_\eps u\|_{L^2_A(M)}=1$, estimate~\eqref{eq:cluster-trace-distance} ensures that $\|\varphi\|_{L^2_A(M)}\ge 1/2$ for small~$\eps$.
Setting $\psi=\varphi$ in~\eqref{eq:cluster-pairing} and applying~\eqref{eq:closed-eigen-trace} and~\eqref{eq:cluster-trace-distance}, we obtain
\begin{align}
    |\lambda-\nu|
    \le 4\|\Tr_\eps u\|_{L^2(\p M_\eps)}\|\Tr_\eps\varphi\|_{L^2(\p M_\eps)}
    \le C\eps^{q-1},
\end{align}
which completes the proof of~(i).
Finally, choose an $L^2_A(M)$-orthonormal basis $T_\eps u_1,\dots,T_\eps u_m$ of $E_\eps(I)$ consisting of zero-extended eigenspinors.
For any $\psi=\sum_{j=1}^m c_jT_\eps u_j$, since $P_\nu$ is the $L^2(M)$-orthogonal projection onto $\Eigen(\D,A,\nu)$, the Cauchy--Schwarz inequality and~\eqref{eq:cluster-trace-distance} imply
\begin{align}
    \|\psi-P_\nu\psi\|_{L^2(M)}
    \le \|\psi-P_\nu^A\psi\|_{L^2(M)}
     \le \sum_{j=1}^m |c_j|\,\|T_\eps u_j-P_\nu^A T_\eps u_j\|_{L^2(M)}
    \le C\delta_\eps\sum_{j=1}^m |c_j|
    \le C\sqrt m\,\delta_\eps\|\psi\|_{L^2_A(M)},
\end{align}
which proves~(ii).
\end{proof}

\subsection{Normal-sphere averages and asymptotic expansion of spectral clusters}

The identity~\eqref{eq:cluster-pairing} suggests a finer expansion of the weighted chiral eigenvalues.
Indeed, with $\lambda$, $u$ and $\varphi=P_\nu^A T_\eps u$ as in the proof of Proposition~\ref{prop:cluster-apriori}, we have, for every $\psi\in\Eigen(\D,A,\nu)$ with $\|\psi\|_{L^2_A(M)}=1$,
\begin{align}
    (\lambda-\nu)(\varphi,\psi)_{L^2_A(M)}
    =\int_{\p M_\eps}\Abracket{G\varphi,\psi}\,\dd S_g
    +\int_{\p M_\eps}\Abracket{G(u-J_\eps\varphi),\psi}\,\dd S_g
    \eqqcolon I_1+I_2.
\end{align}
For a continuous spinor $\xi$ and $0\le r<r_0$, write
\begin{align}
    \xi_{y,r}(\omega)\coloneqq\mathsf P_{y,\omega}^r\bigl(\xi(\Phi(y,\omega,r))\bigr)\in(\Sigma_g M)_y,
    \qquad \omega\in S(N_yY),
\end{align}
so that $\xi_{y,0}(\omega)=\xi_0(y)\coloneqq\xi(y)$. For $u_{y,\eps}(\omega)$ we use the same notation with $\Tr_\eps u$ in place of $\xi$.
Since $G$ is parallel, the area formula~\eqref{eq:boundary-area-formula} and Fubini's theorem imply
\begin{align}
    \eps^{1-q}I_1
    &=\vol(\sph^{q-1})\int_Y\fint_{S(N_yY)}
    \Abracket{G\varphi_{y,\eps}(\omega),\psi_{y,\eps}(\omega)}\vartheta(y,\omega,\eps)\,\dv_{\sph^{q-1}}\,\dv_Y,\\
    \eps^{1-q}I_2
    &=\vol(\sph^{q-1})\int_Y\fint_{S(N_yY)}
    \Abracket{G\bigl(u_{y,\eps}(\omega)-\varphi_{y,\eps}(\omega)\bigr),\psi_{y,\eps}(\omega)}\vartheta(y,\omega,\eps)\,\dv_{\sph^{q-1}}\,\dv_Y.
\end{align}

Since $\vartheta=1+O(\eps)$, it follows from~\eqref{eq:closed-elliptic} and~\eqref{eq:cluster-leading-form} that $\eps^{1-q}I_1=(\mathcal L_{\nu,A}\varphi,\psi)_{L^2_A(M)}+O(\eps^\beta)$, where $\beta>1/2$.
The term involving both increments $\varphi_{y,\eps}(\omega)-\varphi_0(y)$ and $\psi_{y,\eps}(\omega)-\psi_0(y)$ is already $O(\eps^{2\beta})$.
Since $\varphi_0,\psi_0\in H^{1/2}(Y)$, an $O(\eps)$ bound for the average of each increment in $H^{-1/2}(Y)$ would thus improve the error to $O(\eps)$.

For $I_2$, the trace estimates~\eqref{eq:closed-eigen-trace} and~\eqref{eq:cluster-trace-distance} provide only $\eps^{1-q}I_2=O(1)$.
To satisfy the chiral boundary condition, we shall add $\gamma(\omega)G\varphi_{y,\eps}(\omega)$ to $\varphi_{y,\eps}(\omega)$.
The resulting pairing in the proof of Proposition~\ref{prop:cluster-reduction} involves the average of $\gamma(\omega)\p_r\psi_{y,r}(\omega)$.

Let~$\xi\in W^{1,p}(M,\Sigma_g M)$ for some~$p\in(2n,+\infty)$ be such that~$\D\xi\in L^\infty(M,\Sigma_g M)$.
As radial parallel transport identifies all the fibres over the normal sphere with $(\Sigma_g M)_y$, we define the \emph{normal-sphere averages}
\begin{align}
    (\mathcal N_r\xi)(y)&\coloneqq\fint_{S(N_yY)}\xi_{y,r}(\omega)\,\dv_{\sph^{q-1}},\\
    \bigl(\mathcal N_r(\gamma(\mathbf n)\xi)\bigr)(y)&=\fint_{S(N_yY)}\gamma(\omega)\xi_{y,r}(\omega)\,\dv_{\sph^{q-1}},
\end{align}
where the second identity follows from compatibility with Clifford multiplication.
By continuity at $r=0$ we set the two averages equal to $\xi_0$ and $0$, respectively, since $\gamma(\omega)$ is odd in $\omega$.
We write $H^{\pm1/2}(Y)$ for $H^{\pm1/2}(Y,\Sigma_g M|_Y)$, with counting measure when $\dim Y=0$. For almost every $r\in(0,r_0)$, set
\begin{align}
    \Theta_\xi(r)\coloneqq\parenthesis{\int_{S(NY)}|\snabla\xi(\Phi(y,\omega,r))|^p\,\dv_{S(NY)}}^{1/p}.
\end{align}

\begin{lemma}\label{lem:spherical-average}
Both averages are locally absolutely continuous on $[0,r_0)$ with values in $L^2(Y,\Sigma_g M|_Y)$.
There exists $C>0$, depending only on $(M,g)$, $Y$, $r_0$ and $p$, such that for $0<r<r_0$,
\begin{align}
    \int_0^{r_0}\Theta_\xi(t)^p t^{q-1}\,\dd t
    &\le C\|\snabla\xi\|_{L^p(M)}^p,\\
    \|\mathcal N_r\xi-\xi_0\|_{H^{-1/2}(Y)}+\|\mathcal N_r(\gamma(\mathbf n)\xi)\|_{H^{-1/2}(Y)}
    &\le Cr\bigl(\|\xi\|_{W^{1,p}(M)}+\|\D\xi\|_{L^\infty(M)}\bigr),
\end{align}
and for almost every such~$r$,
\begin{align}
    \|\p_r\mathcal N_r(\gamma(\mathbf n)\xi)\|_{H^{-1/2}(Y)}
    \le C\bigl(\|\xi\|_{W^{1,p}(M)}+\|\D\xi\|_{L^\infty(M)}+r\Theta_\xi(r)\bigr).
\end{align}
\end{lemma}

\begin{proof}
The first estimate follows from~\eqref{eq:tubular-density}.
In particular, H\"older's inequality implies
\begin{align}
    \int_0^r t^{\alpha-1}\Theta_\xi(t)\,\dd t
    \le C_\alpha r^{\alpha-q/p}\|\snabla\xi\|_{L^p(M)},
    \qquad \alpha>q/p.
\end{align}
Since $\p_r\xi_{y,r}(\omega)$ is the parallel transport of $\snabla_{\mathbf n}\xi$, the weak derivatives of both averages on $(0,r_0)$ are bounded in $L^2(Y)$ by $C\Theta_\xi(r)$.
Taking $\alpha=1$ and using continuity at $r=0$ proves the absolute continuity.

Choose local coordinates $(y^1,\ldots,y^{n-q})$ on $Y$ and an orthonormal frame $\{n_a\}_{a=1}^q$ of $NY$ over the coordinate patch.
Write $z=\sum_a z^a n_a(y)=r\omega$ and extend a local spinor frame by radial parallel transport, so that $\widetilde\xi(y,r\omega)\coloneqq\xi_{y,r}(\omega)$ represents $\xi$ in the tubular coordinates $(y,z)$.
Evaluating the first-order coefficients of $\D$ at $z=0$, we obtain the tangential and normal operators
\begin{align}
    D^\top\coloneqq\sum_{i=1}^{n-q}\gamma(\nabla y^i)|_Y\,\p_{y^i},
    \qquad
    D^\bot\coloneqq\sum_{a=1}^q\gamma(n_a)\p_{z^a}.
\end{align}
Since $\nabla z^a=n_a$ along $Y$, smoothness of the coefficients implies
\begin{align}
    \mathsf P_{y,\omega}^r\bigl((\D\xi)(\Phi(y,\omega,r))\bigr)
    =(D^\top+D^\bot)\widetilde\xi(y,r\omega)
    +O\bigl((|\xi|+r|\snabla\xi|)(\Phi(y,\omega,r))\bigr).
\end{align}

The normal part determines the radial derivatives of both averages.
By Fubini's theorem, $\widetilde\xi(y,\cdot)$ belongs locally to $W^{1,p}$ on the normal ball for almost every $y$. For such $y$ we apply the divergence theorem on $B_r(0)\subset N_yY$ to the fields with components $\gamma(n_a)\widetilde\xi$ and $\gamma(z)\gamma(n_a)\widetilde\xi$.
Their divergences are $D^\bot\widetilde\xi$ and $-q\widetilde\xi+\gamma(z)D^\bot\widetilde\xi$, and their normal components are $\gamma(\omega)\widetilde\xi$ and $-r\widetilde\xi$, respectively.
After division by $\vol(\sph^{q-1})$ and differentiation in $r$, the terms $-qr^{q-1}(\mathcal N_r\xi)(y)$ in the second identity cancel. Thus
\begin{align}
    r^{1-q}\p_r\bigl(r^{q-1}\mathcal N_r(\gamma(\mathbf n)\xi)\bigr)(y)
    &=\fint_{S(N_yY)}(D^\bot\widetilde\xi)(y,r\omega)\,\dv_{\sph^{q-1}},\\
    \p_r(\mathcal N_r\xi)(y)
    &=-\fint_{S(N_yY)}\gamma(\omega)(D^\bot\widetilde\xi)(y,r\omega)\,\dv_{\sph^{q-1}}.
\end{align}

Substituting for $D^\bot\widetilde\xi$ from the local expression for $\D$, we need only estimate the tangential term in $H^{-1/2}(Y)$, since the other terms are controlled in $L^2(Y)$.
With the components of $\omega$ fixed, Morrey's inequality bounds $\xi_{\cdot,r}(\omega)$ locally in $C^{0,\beta}$ by $C\|\xi\|_{W^{1,p}(M)}$, uniformly in $r$ and $\omega$, where $\beta=1-n/p>1/2$.
Since $C^{0,\beta}\hookrightarrow H^{1/2}$ and $D^\top$ differentiates only in $y$, both $D^\top\xi_{\cdot,r}(\omega)$ and $\gamma(\omega)D^\top\xi_{\cdot,r}(\omega)$ satisfy the same bound in $H^{-1/2}$.
Averaging in $\omega$ and using a partition of unity on $Y$, we thus bound the right-hand sides of both radial identities in $H^{-1/2}(Y)$ by
\begin{align}
    C\bigl(\|\xi\|_{W^{1,p}(M)}+\|\D\xi\|_{L^\infty(M)}+r\Theta_\xi(r)\bigr).
\end{align}
Integrating the radial identities from $0$ to $r$, using $(t/r)^{q-1}\le1$ and the above integral estimate with $\alpha=2$, proves the $O(r)$ bounds.
In the first identity we now subtract $\frac{q-1}{r}\mathcal N_r(\gamma(\mathbf n)\xi)$ from both sides to obtain the derivative estimate.
\end{proof}

\begin{prop}\label{prop:cluster-reduction}
Under the assumptions of Proposition~\ref{prop:cluster-apriori}, let $0<\eps<\eps_I$ and let $u$ be an $L^2_A(M_\eps)$-normalized chiral eigenspinor with eigenvalue $\lambda\in I$.
Then $\varphi=P_\nu^A T_\eps u$ satisfies
\begin{align}
    \bigl\|(\lambda-\nu)\varphi-\eps^{q-1}\mathcal L_{\nu,A}\varphi\bigr\|_{L^2_A(M)}
    \le C\eps^{q-1}\tau_\eps,
\end{align}
where $C$ is independent of $\eps$, $\lambda$ and~$u$.
\end{prop}

\begin{proof}
For $\psi\in\Eigen(\D,A,\nu)$ with $\|\psi\|_{L^2_A(M)}=1$, consider the decomposition into $I_1$ and $I_2$ above.
Fix $p>2n$ and set $\beta=1-n/p$.
The bounds in~\eqref{eq:closed-elliptic} and Lemma~\ref{lem:spherical-average} hold uniformly for $\varphi$ and $\psi$, as $\|\varphi\|_{L^2_A(M)}\le1$.
Expanding the inner product in the normal-sphere integral for $I_1$ about $(\varphi_0(y),\psi_0(y))$ and using $\vartheta=1+O(\eps)$, we obtain
\begin{align}
    \eps^{1-q}I_1-(\mathcal L_{\nu,A}\varphi,\psi)_{L^2_A(M)}
    =\vol(\sph^{q-1})\Bigl((\mathcal N_\eps\varphi-\varphi_0,G\psi_0)_{L^2(Y)}
       +(\mathcal N_\eps\psi-\psi_0,G\varphi_0)_{L^2(Y)}\Bigr)
    +O(\eps+\eps^{2\beta}).
\end{align}
Both pairings are $O(\eps)$ by Lemma~\ref{lem:spherical-average} and $H^{-1/2}$--$H^{1/2}$ duality.

It remains to show that $I_2=O(\delta_\eps^2)$.
By the two eigenvalue equations and Proposition~\ref{prop:cluster-apriori},
\begin{align}\label{eq:cluster-shifted-remainder}
    \|(\D+sA)(u-J_\eps\varphi)\|_{L^2(M_\eps)}
    &=\|(\nu+s)A(u-J_\eps\varphi)+(\lambda-\nu)Au\|_{L^2(M_\eps)}\\
    &\le C\bigl(\|T_\eps u-\varphi\|_{L^2(M)}+|\lambda-\nu|\bigr)\le C\delta_\eps.
\end{align}
To use the inverse $R_{s,\eps}$, we first correct $J_\eps\varphi$ along $\p M_\eps$.
Choose $\chi\in C_c^\infty([0,r_0))$ equal to $1$ on $[0,r_0/2]$ and set
\begin{align}
    V_\xi\coloneqq\chi(r)(\eps/r)^{q-1}\gamma(\mathbf n)G\xi,\qquad \xi\in\{\varphi,\psi\},
\end{align}
extended by zero outside $U_{r_0}(Y)$.
On $\p M_\eps$ the trace of $J_\eps\varphi+V_\varphi$ is $(\id+\gamma(\mathbf n_\eps)G)\Tr_\eps\varphi$, so $u-J_\eps\varphi-V_\varphi\in\Dom(\D_\eps)$.
Moreover, $\Abracket{\gamma(\mathbf n_\eps)(u-J_\eps\varphi),V_\psi}=\Abracket{G(u-J_\eps\varphi),\psi}$ there, whence Green's formula~\eqref{eq:green} implies
\begin{align}\label{eq:I2-decomp}
    I_2=(u-J_\eps\varphi,(\D+sA)V_\psi)_{L^2(M_\eps)}
        -((\D+sA)(u-J_\eps\varphi),V_\psi)_{L^2(M_\eps)}.
\end{align}

The power $q-1$ cancels the singular term in $\diverg\mathbf n=(q-1)/r+\p_r\log\vartheta$.
Indeed, since $\D\circ\gamma(\mathbf n)+\gamma(\mathbf n)\circ\D=-2\snabla_{\mathbf n}-(\diverg\mathbf n)\id$ and $\D(G\xi)=-\nu GA\xi$, we have on $\{\eps<r<r_0\}$
\begin{align}
    (\D+sA)V_\xi=-2\chi(r)(\eps/r)^{q-1}G\snabla_{\mathbf n}\xi+O\bigl((\eps/r)^{q-1}\bigr).
\end{align}
Set $p_*=2n/(n+1)$ and $p_*'=2n/(n-1)$.
By~\eqref{eq:tau-eps} and $p_*'(q-1)>q$, we have
\begin{align}
    \int_\eps^{r_0}(\eps/r)^{2(q-1)}r^{q-1}\,\dd r\le C\delta_\eps^2,\qquad
    \int_\eps^{r_0}(\eps/r)^{p_*'(q-1)}r^{q-1}\,\dd r\le C\eps^q.
\end{align}
Since $q/p_*'\ge(q-1)/2$ and $\|\snabla\xi\|_{L^{2n}(M)}\le C$, H\"older's inequality implies
\begin{align}
    \|V_\xi\|_{L^2(M_\eps)}+\|(\D+sA)V_\xi\|_{L^{p_*}(M_\eps)}\le C\delta_\eps,
    \qquad \|(\D+sA)V_\xi\|_{L^2(M_\eps)}\le C\eps^{(q-1)/2}.
\end{align}

By interpolation between $R_s\colon H^{-1}(M)\to L^2(M)$ and $R_s\colon L^2(M)\to H^1(M)$, we have $R_s\colon H^{-1/2}(M)\to H^{1/2}(M)$.
Using $H^{1/2}(M)\hookrightarrow L^{p_*'}(M)$ and comparing $\widehat R_{s,\eps}$ with $R_s$ via~\eqref{eq:shift-norm}, we obtain for all $f,g\in L^2(M_\eps)$,
\begin{align}
    \bigl|(R_{s,\eps}f,g)_{L^2(M_\eps)}\bigr|
    &\le\bigl|(R_s T_\eps f,T_\eps g)_{L^2(M)}\bigr|+C\tau_\eps\|f\|_{L^2(M_\eps)}\|g\|_{L^2(M_\eps)}\\
    &\le C\|f\|_{L^{p_*}(M_\eps)}\|g\|_{L^{p_*}(M_\eps)}
    +C\tau_\eps\|f\|_{L^2(M_\eps)}\|g\|_{L^2(M_\eps)}.
\end{align}
Since $u-J_\eps\varphi-V_\varphi=R_{s,\eps}(\D+sA)(u-J_\eps\varphi-V_\varphi)$, the preceding bounds and~\eqref{eq:cluster-shifted-remainder} imply
\begin{align}
    \bigl|(u-J_\eps\varphi-V_\varphi,(\D+sA)V_\psi)_{L^2(M_\eps)}\bigr|
    \le C(\delta_\eps^2+\tau_\eps\eps^{q-1})\le C\delta_\eps^2.
\end{align}

Thus, by~\eqref{eq:I2-decomp}, $I_2=(V_\varphi,(\D+sA)V_\psi)_{L^2(M_\eps)}+O(\delta_\eps^2)$.
By $G\gamma(\mathbf n)G=-\gamma(\mathbf n)$ and radial parallel transport,
\begin{align}
    I_2=2\int_\eps^{r_0}\chi(r)^2(\eps/r)^{2(q-1)}r^{q-1}
    \int_{S(NY)}\vartheta\,\Abracket{\gamma(\omega)\varphi_{y,r}(\omega),\p_r\psi_{y,r}(\omega)}
    \,\dv_{S(NY)}\,\dd r+O(\delta_\eps^2).
\end{align}
Writing $\vartheta\varphi_{y,r}(\omega)=\varphi_0(y)+O(r^\beta)$ and using the skew-adjointness of $\gamma(\omega)$, we see that the inner integral is
\begin{align}
    -\vol(\sph^{q-1})\bigl(\p_r\mathcal N_r(\gamma(\mathbf n)\psi),\varphi_0\bigr)_{L^2(Y)}
    +O(r^\beta\Theta_\psi(r))=O\bigl(1+r^\beta\Theta_\psi(r)\bigr)
\end{align}
by Lemma~\ref{lem:spherical-average}.
As $(\eps/r)^{2(q-1)}\le(\eps/r)^q$ for $r\ge\eps$ and $\beta>q/p$, the integral estimate in the proof of the lemma with $\alpha=\beta$ implies
\begin{align}
    |I_2|\le C\delta_\eps^2+C\eps^q\int_0^{r_0}r^{\beta-1}\Theta_\psi(r)\,\dd r\le C\delta_\eps^2.
\end{align}
Since $\eps^q\le\delta_\eps^2=\eps^{q-1}\tau_\eps$, the conclusion follows from~\eqref{eq:cluster-pairing} and the expansion of $I_1$ by taking supremum over~$\psi$.
\end{proof}

With the a priori bounds of Proposition~\ref{prop:cluster-apriori} and the finite-dimensional reduction of Proposition~\ref{prop:cluster-reduction} in place, we now complete the proof of Theorem~\ref{thm:main-asymptotic}.

\begin{proof}[Proof of Theorem~\ref{thm:main-asymptotic}]
Let $\eps_I \in (0, \eps_0]$ be as in Proposition~\ref{prop:cluster-apriori}.
For every $0 < \eps < \eps_I$, the interval $I$ contains exactly $m$ weighted chiral eigenvalues, counted with real multiplicity, which we list in nondecreasing order as $\ell_1^\eps(A) \le \cdots \le \ell_m^\eps(A)$.
Choose corresponding $L^2_A(M_\eps)$-orthonormal eigenspinors $u_1,\dots,u_m \in \Dom(\D_\eps)$, and set $\varphi_j \coloneqq P_\nu^A T_\eps u_j$ and $z_j \coloneqq T_\eps u_j - \varphi_j$ for $1 \le j \le m$.

Since $z_i$ is $L^2_A(M)$-orthogonal to $\Eigen(\D,A,\nu)$ and $\|z_i\|_{L^2_A(M)} \le \sqrt{\Lambda}\|z_i\|_{L^2(M)} \le C\delta_\eps$ by Proposition~\ref{prop:cluster-apriori}(ii), the Gram matrix of $\{\varphi_1,\dots,\varphi_m\}$ in $L^2_A(M)$ satisfies
\begin{align*}
    C_\eps \coloneqq \bigl((\varphi_j,\varphi_i)_{L^2_A(M)}\bigr)_{i,j=1}^m
    = \id - \bigl((z_j,z_i)_{L^2_A(M)}\bigr)_{i,j=1}^m
    = \id + O(\delta_\eps^2).
\end{align*}
For all sufficiently small $\eps > 0$, the symmetric matrix $C_\eps$ is positive definite; by the spectral theorem and the smoothness of $t \mapsto t^{-1/2}$ near $1$, we have $C_\eps^{-1/2} = \id + O(\delta_\eps^2)$.
Hence the spinors
\begin{align*}
    e_j \coloneqq \sum_{k=1}^m (C_\eps^{-1/2})_{kj}\varphi_k, \qquad 1 \le j \le m,
\end{align*}
form an $L^2_A(M)$-orthonormal basis of $\Eigen(\D,A,\nu)$ satisfying $\|e_j - \varphi_j\|_{L^2_A(M)} \le C\delta_\eps^2$.

Pairing Proposition~\ref{prop:cluster-reduction} for $(\ell_j^\eps(A), u_j)$ with $e_i$ and replacing $\varphi_j$ by $e_j$ using the boundedness of $I$ and $\mathcal L_{\nu,A}$, we obtain
\begin{align*}
    \eps^{q-1}(\mathcal L_{\nu,A}e_j, e_i)_{L^2_A(M)}
    = \bigl(\ell_j^\eps(A) - \nu\bigr)\delta_{ij} + O(\eps^{q-1}\tau_\eps),
    \qquad 1 \le i, j \le m.
\end{align*}
Set $B_\eps \coloneqq \eps^{q-1}\bigl((\mathcal L_{\nu,A}e_j, e_i)_{L^2_A(M)}\bigr)_{i,j=1}^m$ and $\Delta_\eps \coloneqq \diag\bigl(\ell_1^\eps(A) - \nu,\dots,\ell_m^\eps(A) - \nu\bigr)$.
Then $\|B_\eps - \Delta_\eps\|_{\mathrm{op}} \le C\eps^{q-1}\tau_\eps$.
Applying the Courant--Fischer min--max principle to the real symmetric matrices $B_\eps$ and $\Delta_\eps$, whose ordered eigenvalues are $\eps^{q-1}\mu_1 \le \cdots \le \eps^{q-1}\mu_m$ and $\ell_1^\eps(A) - \nu \le \cdots \le \ell_m^\eps(A) - \nu$, respectively, implies
\begin{align*}
    \bigl|\ell_j^\eps(A) - \nu - \eps^{q-1}\mu_j\bigr|
    \le \|B_\eps - \Delta_\eps\|_{\mathrm{op}}
    \le C\eps^{q-1}\tau_\eps,
    \qquad 1 \le j \le m,
\end{align*}
which completes the proof.
\end{proof}

\subsection{Signs of the small eigenvalues and convergence of the weighted eigenvalues}
When $h_0 = \dim_\C\ker\D > 0$, Proposition~\ref{prop:cluster-apriori}(i) at $\nu = 0$ shows that $(-s, s)$ contains $2h_0$ nonzero weighted chiral eigenvalues tending to~$0$, but does not determine the multiplicities on each side of~$0$.
To determine the signs of these small weighted chiral eigenvalues, we first count the positive and negative eigenvalues for $A = \id$ using cutoffs of harmonic spinors in $H^\pm$ of \eqref{eq:kernel-chiral}, and then pass to a general weight $A \in \cP$ via a min--max comparison of weights.

\begin{lemma}\label{lem:signed-count}
Assume that $h_0 = \dim_\C\ker\D > 0$, set $s = \frac{1}{2}\sigma(A)$, and let $\eps_0 \in (0, r_0/2)$ be as in Proposition~\ref{prop:shift-uniform}.
Then there exists $\eps_0' \in (0, \eps_0]$ such that for every $0 < \eps < \eps_0'$, the interval $(-s, s)$ contains exactly $2h^+$ positive and $2h^-$ negative weighted chiral eigenvalues, counted with real multiplicities.
\end{lemma}

\begin{proof}
We first define suitable cutoff functions, starting with a smooth function $\eta \in C^\infty(\R, [0,1])$ such that
\begin{align*}
    \eta|_{(-\infty,0]} \equiv 0, \qquad
    \eta|_{[1,+\infty)} \equiv 1, \qquad
    0 \le \eta' \le 2.
\end{align*}
Fix $0<\eps<\frac{r_0}{16}$ and set
\begin{align*}
    \rho_\eps \coloneqq
    \begin{cases}
        3\eps, & q > 2,\\
        \sqrt{r_0\eps}, & q = 2,
    \end{cases}
\end{align*}
so that $U_{\rho_\eps}(Y)\subset U_{r_0}(Y)$ and~$\vol(U_{\rho_\eps}(Y)) \to 0$ as~$\eps \searrow 0$ by~\eqref{eq:tube-volume}.

For~$q > 2$, we consider the cutoff function~$\chi_\eps \in C^\infty(M,[0,1])$ such that~$\chi_\eps|_{M_{3\eps}} \equiv 1$ and on~$U_{3\eps}(Y)$ it is defined by
\begin{align*}
    \chi_\eps(y,\omega,r) = \eta\parenthesis{\frac{r-2\eps}{\eps}}.
\end{align*}
Then~$\nabla\chi_\eps$ is supported in~$\overline{U_{3\eps}(Y)} \setminus U_{2\eps}(Y) \subset M_\eps$, with
\begin{align*}
    \|\nabla\chi_\eps\|_{L^2(M)}^2 \le C_\vartheta\vol(S(NY))\frac{4(3^q - 2^q)}{q}\,\eps^{q-2}.
\end{align*}
For~$q = 2$, we have~$\rho_\eps > 4\eps$ and $\log(\rho_\eps/(2\eps)) > \log 2$. Take~$\chi_\eps \in C^\infty(M,[0,1])$ with~$\chi_\eps|_{M_{\rho_\eps}} \equiv 1$, while on~$U_{\rho_\eps}(Y)$,
\begin{align*}
    \chi_\eps(y,\omega,r) \coloneqq
    \begin{cases}
        0, & r \le 2\eps,\\
        \eta\parenthesis{\dfrac{\log(r/(2\eps))}{\log(\rho_\eps/(2\eps))}}, & 2\eps < r < \rho_\eps,\\
        1, & r \ge \rho_\eps.
    \end{cases}
\end{align*}
Then~$\nabla\chi_\eps$ is supported in~$\overline{U_{\rho_\eps}(Y)} \setminus U_{2\eps}(Y)$ with
\begin{align*}
    \|\nabla\chi_\eps\|_{L^2(M)}^2
    \le \frac{4C_\vartheta\vol(S(NY))}{\log(\rho_\eps/(2\eps))}.
\end{align*}
Note that~$\log(\rho_\eps/(2\eps)) = \frac{1}{2}\log(r_0/(4\eps)) \to +\infty$ as~$\eps \searrow 0$.
\medskip

In the case~$A = \id$, set~$d \coloneqq \frac{1}{2}\sigma(\id) > 0$, and let $V_\eps^+$ and $V_\eps^-$ be the real spans of the unweighted chiral eigenspinors with eigenvalues in $(0, d)$ and $(-d, 0)$, respectively. 
Since~$\ker\D$ is a finite-dimensional space of smooth harmonic spinors, there exists~$C_0>0$ such that~$\|\phi\|_{L^\infty(M)}\le C_0$ for every~$L^2$-normalized $\phi\in\ker\D$, meaning $\|\phi\|_{L^2(M)}=1$.

The lower bound $\dim_\R V_\eps^\pm\ge2h^\pm$ is trivial when $h^\pm = 0$; so let us assume~$h^+>0$ without loss of generality. 
For any~$L^2$-normalized $\phi \in H^+$, consider the spinor $\phi_\eps \coloneqq \chi_\eps J_\eps \phi$.
Because $\phi_\eps$ vanishes near $\p M_\eps$, we have $\operatorname{Tr}_\eps\phi_\eps = 0$ and hence $\phi_\eps \in \Dom(\D_\eps)$, with $G\phi_\eps = \phi_\eps$ and
\begin{align*}
    \D_\eps \phi_\eps = \gamma(\nabla\chi_\eps)\phi|_{M_\eps} + \chi_\eps(\D \phi)|_{M_\eps} = \gamma(\nabla\chi_\eps)\phi|_{M_\eps}.
\end{align*}
By the volume estimate~\eqref{eq:tube-volume} and the preceding bounds on $\|\nabla\chi_\eps\|_{L^2(M)}$,
\begin{align*}
    1 - \|\phi_\eps\|_{L^2(M_\eps)}^2
    \le C_0^2\vol(U_{\rho_\eps}(Y)) \longrightarrow 0,
    \qquad
    \|\D_\eps \phi_\eps\|_{L^2(M_\eps)}^2
    \le C_0^2\|\nabla\chi_\eps\|_{L^2(M)}^2 \longrightarrow 0
\end{align*}
as~$\eps \searrow 0$, uniformly for all~$L^2$-normalized~$\phi \in H^+$.
Thus, for all sufficiently small~$\eps>0$ and every $L^2$-normalized~$\phi \in H^+$,
\begin{align*}
    \|\phi_\eps\|_{L^2(M_\eps)} > 0, \qquad
    \|\D_\eps \phi_\eps\|_{L^2(M_\eps)} \le \frac{d}{2}\|\phi_\eps\|_{L^2(M_\eps)}.
\end{align*}
We now show that for all such~$\eps$, the cutoff~$\phi_\eps$ has a nonzero projection onto~$V_\eps^+$. Indeed, writing~$v_\eps \coloneqq \D_\eps^{-1}\phi_\eps \in \Dom(\D_\eps)$, we have
\begin{align}\label{eq:cutoff-sign}
    (\D_\eps^{-1}\phi_\eps, \phi_\eps)_{L^2(M_\eps)}
    = (v_\eps, G\phi_\eps)_{L^2(M_\eps)}
    = (Gv_\eps, \D_\eps v_\eps)_{L^2(M_\eps)}
    = \frac{1}{2}\|\operatorname{Tr}_\eps v_\eps\|_{L^2(\p M_\eps)}^2 \ge 0.
\end{align}
Recall that~$\braces{\varphi_k^\eps}_{k\in\bZ\setminus\braces{0}}$ is an~$L^2(M_\eps)$-orthonormal basis consisting of eigenspinors for~$\D_\eps$ with eigenvalues~$\lambda_k^\eps$, with~$A = \id$ omitted from the notation; see Section~\ref{sec:prelim}.
In the expansion
\begin{align*}
    \phi_\eps = \sum_{k\in\bZ\setminus\braces{0}} c_k \varphi_k^\eps,
\end{align*}
we group the terms according to $0 < \lambda_k^\eps < d$, $-d < \lambda_k^\eps < 0$, and $|\lambda_k^\eps| \ge d$, and write
\begin{align*}
    \phi_\eps = \phi_\eps^+ + \phi_\eps^- + \phi_\eps^\perp.
\end{align*}
Then $\|\phi_\eps\|_{L^2(M_\eps)}^2 = \|\phi_\eps^+\|_{L^2(M_\eps)}^2 + \|\phi_\eps^-\|_{L^2(M_\eps)}^2 + \|\phi_\eps^\perp\|_{L^2(M_\eps)}^2$ and
\begin{align*}
    d^2\|\phi_\eps^\perp\|_{L^2(M_\eps)}^2
    \le \sum_{|\lambda_k^\eps| \ge d}(\lambda_k^\eps)^2 c_k^2
    \le \|\D_\eps \phi_\eps\|_{L^2(M_\eps)}^2
    \le \frac{d^2}{4}\|\phi_\eps\|_{L^2(M_\eps)}^2,
\end{align*}
where the last step uses the estimate for the cutoff spinor.
It follows that $\|\phi_\eps^\perp\|_{L^2(M_\eps)}^2 \le \frac{1}{4}\|\phi_\eps\|_{L^2(M_\eps)}^2$.
If $\phi_\eps^+ = 0$, then $\|\phi_\eps^-\|_{L^2(M_\eps)}^2 = \|\phi_\eps\|_{L^2(M_\eps)}^2 - \|\phi_\eps^\perp\|_{L^2(M_\eps)}^2$ and
\begin{align*}
    (\D_\eps^{-1}\phi_\eps, \phi_\eps)_{L^2(M_\eps)}
    &\le -\frac{1}{d}\|\phi_\eps^-\|_{L^2(M_\eps)}^2 + \frac{1}{d}\|\phi_\eps^\perp\|_{L^2(M_\eps)}^2\\
    &= \frac{2\|\phi_\eps^\perp\|_{L^2(M_\eps)}^2 - \|\phi_\eps\|_{L^2(M_\eps)}^2}{d}
    \le -\frac{\|\phi_\eps\|_{L^2(M_\eps)}^2}{2d} < 0,
\end{align*}
contradicting~\eqref{eq:cutoff-sign}.
Thus $\phi_\eps^+ \neq 0$ for every~$L^2$-normalized $\phi \in H^+$, hence also for every nonzero~$\phi \in H^+$.
Therefore the real-linear map
\begin{align*}
    H^+ \longrightarrow V_\eps^+, \qquad \phi \longmapsto \phi_\eps^+,
\end{align*}
is injective, and consequently $\dim_\R V_\eps^+ \ge 2h^+$.

The same argument on $H^-$, where $G\phi_\eps = -\phi_\eps$ reverses the sign in~\eqref{eq:cutoff-sign}, shows that $\phi \mapsto \phi_\eps^-$ is injective from $H^-$ into $V_\eps^-$, so $\dim_\R V_\eps^- \ge 2h^-$.
On the other hand, Proposition~\ref{prop:cluster-apriori}(i) for $A = \id$ on $(-d, d)$ implies
\begin{align*}
    \dim_\R V_\eps^+ + \dim_\R V_\eps^- = 2h_0 = 2h^+ + 2h^-,
\end{align*}
for all sufficiently small~$\eps>0$.
Hence $\dim_\R V_\eps^\pm = 2h^\pm$, and therefore
\begin{align}\label{eq:unweighted-gap}
    \lambda_{2h^+ + 1}^\eps(\id) \ge d,
    \qquad
    \bigl|\lambda_{-(2h^- + 1)}^\eps(\id)\bigr| \ge d.
\end{align}

\medskip

We now pass to a general weight $A \in \cP$.
By Lemma~\ref{lem:weighted-chiral-spectrum}, the compact self-adjoint operator $K_\eps = A^{1/2}\D_\eps^{-1}A^{1/2}$ on $L^2(M_\eps)$ satisfies $\alpha_j(K_\eps) = \lambda_j^\eps(A)^{-1}$, while $\alpha_j(\D_\eps^{-1}) = \lambda_j^\eps(\id)^{-1}$ for all $j \ge 1$.
Let $V \subset L^2(M_\eps)$ be the span of orthonormal eigenvectors corresponding to the first~$j$ positive eigenvalues of $K_\eps$.
For every $v \in V$, since $\|A^{1/2}v\|_{L^2(M_\eps)}^2 \le \Lambda\|v\|_{L^2(M_\eps)}^2$,
\begin{align*}
    (\D_\eps^{-1}A^{1/2}v, A^{1/2}v)_{L^2(M_\eps)}
    = (K_\eps v, v)_{L^2(M_\eps)}
    \ge \alpha_j(K_\eps)\|v\|_{L^2(M_\eps)}^2
    \ge \frac{\alpha_j(K_\eps)}{\Lambda}\|A^{1/2}v\|_{L^2(M_\eps)}^2.
\end{align*}
Since $A^{1/2}$ is injective on $L^2(M_\eps)$, we have $\dim_\R(A^{1/2}V) = j$, so the min--max formula implies $\alpha_j(\D_\eps^{-1}) \ge \Lambda^{-1}\alpha_j(K_\eps)$, that is, $\lambda_j^\eps(A) \ge \Lambda^{-1}\lambda_j^\eps(\id)$.
Replacing $K_\eps$ and $\D_\eps^{-1}$ by $-K_\eps$ and $-\D_\eps^{-1}$ establishes the corresponding estimate for negative eigenvalues, whence
\begin{align}\label{eq:weight-comparison}
    \lambda_j^\eps(A) \ge \frac{1}{\Lambda}\lambda_j^\eps(\id),
    \qquad
    |\lambda_{-j}^\eps(A)| \ge \frac{1}{\Lambda}|\lambda_{-j}^\eps(\id)|,
    \qquad \forall j \ge 1.
\end{align}
Applying~\eqref{eq:weight-comparison} with $j = 2h^+ + 1$ and $j = 2h^- + 1$ respectively, and combining with~\eqref{eq:unweighted-gap}, we obtain
\begin{align*}
    \lambda_{2h^+ + 1}^\eps(A) \ge \frac{d}{\Lambda},
    \qquad
    \bigl|\lambda_{-(2h^- + 1)}^\eps(A)\bigr| \ge \frac{d}{\Lambda}.
\end{align*}
Set $s' \coloneqq \min\{s, d/\Lambda\} > 0$, and let $N_\eps^+(s), N_\eps^-(s)$ denote the total real multiplicities of weighted chiral eigenvalues in $(0, s)$ and $(-s, 0)$, respectively.
By Proposition~\ref{prop:cluster-apriori}(i) on $(-s, s)$ and $(-s', s')$, there exists $\eps_0' \in (0, \eps_{0}]$ such that for all $\eps \in (0, \eps_0')$, estimate~\eqref{eq:unweighted-gap} holds and both $(-s, s)$ and $(-s', s')$ have total real multiplicity $2h^+ + 2h^-$.
Thus all weighted chiral eigenvalues in $(-s, s)$ lie in $(-s', s') \subset (-d/\Lambda, d/\Lambda)$, so
\begin{align*}
    N_\eps^+(s) \le 2h^+, \qquad
    N_\eps^-(s) \le 2h^-, \qquad
    N_\eps^+(s) + N_\eps^-(s) = 2h^+ + 2h^-,
\end{align*}
whence $N_\eps^+(s) = 2h^+$ and $N_\eps^-(s) = 2h^-$.
\end{proof}
\begin{rmk}\label{rmk:weight-comparison}
Inequality~\eqref{eq:weight-comparison} provides a comparison with a constant weight for any bounded measurable weight $A\in\cP$, complementing~\cite[Theorem~1.3]{Qiu2025weighted} where $C^1$ weights positive definite almost everywhere are considered. In particular, for $j\ge 1$,
\begin{align*}
\id\le A\le\Lambda\id
&\quad\Longrightarrow\quad
\Lambda^{-1}\lambda_j^\eps(\id)
\le\lambda_j^\eps(A)\le\lambda_j^\eps(\id),\\
A\le\Lambda\id \le\id
&\quad\Longrightarrow\quad
\lambda_j^\eps(A)\ge\Lambda^{-1}\lambda_j^\eps(\id)
\ge\lambda_j^\eps(\id).
\end{align*}
For the negative eigenvalues the comparison is expressed in absolute values.
\end{rmk}

Combining~\eqref{sp:ordered-comparison}, Theorem~\ref{thm:main-asymptotic}, and Lemma~\ref{lem:signed-count}, we now complete the proof of Corollary~\ref{cor:main-eigen}.

\begin{proof}[Proof of Corollary~\ref{cor:main-eigen}]
Assume first that $h_0 = \dim_\C\ker\D > 0$.
By Lemma~\ref{lemma:weighted closed spectra}, the map $\lambda \mapsto (\lambda + s)^{-1}$ produces
\begin{align*}
    \alpha_1^0 = \cdots = \alpha_{2h_0}^0 = \frac{1}{s}>0,
    \qquad
    \alpha_{2h_0 + k}^0 = \frac{1}{\lambda_k(A) + s} > 0,
    \qquad
    \alpha_{-k}^0 = \frac{1}{\lambda_{-k}(A) + s} < 0,
    \qquad k \ge 1.
\end{align*}
Set $\eps_{\mathrm c} \coloneqq \eps_0' \in (0, \eps_0]$, where $\eps_0'$ is the threshold from Lemma~\ref{lem:signed-count}.
Then for every $0 < \eps < \eps_{\mathrm c}$, the interval $(-s, s)$ contains exactly $2h_0$ nonzero weighted chiral eigenvalues, of which $2h^+$ lie in $(0, s)$ and $2h^-$ lie in $(-s, 0)$, and all $2h_0$ converge to~$0$ as $\eps \searrow 0$ by Proposition~\ref{prop:cluster-apriori}(i).
Since $\lambda \mapsto (\lambda + s)^{-1}$ maps $(-s, s)$ onto $(\frac{1}{2s}, \infty)$ and $[s, \infty)$ into $(0, \frac{1}{2s}]$, the first $2h_0$ positive values $\alpha_1^\eps, \dots, \alpha_{2h_0}^\eps$ correspond to these $2h_0$ small eigenvalues, while for $k \ge 1$, $\alpha_{2h_0 + k}^\eps$ corresponds to $\lambda_{k + 2h^+}^\eps(A) \ge s$ and $\alpha_{-k}^\eps < 0$ corresponds to $\lambda_{-(k + 2h^-)}^\eps(A) < -s$.
By~\eqref{sp:ordered-comparison}, for every $k \ge 1$,
\begin{align*}
    \lambda_{k + 2h^+}^\eps(A) = \frac{1}{\alpha_{2h_0 + k}^\eps} - s \longrightarrow \frac{1}{\alpha_{2h_0 + k}^0} - s = \lambda_k(A),
    \qquad
    \lambda_{-(k + 2h^-)}^\eps(A) = \frac{1}{\alpha_{-k}^\eps} - s \longrightarrow \frac{1}{\alpha_{-k}^0} - s = \lambda_{-k}(A).
\end{align*}

When $\ker\D = \{0\}$, we have $\alpha_k^0 = (\lambda_k(A) + s)^{-1} > 0$ and $\alpha_{-k}^0 = (\lambda_{-k}(A) + s)^{-1} < 0$ for all $k \ge 1$, with $\alpha_1^0 \le \frac{1}{3s}$.
Choose $\eps_{\mathrm c} \in (0, \eps_0]$ so that $\|\widehat K_{s,\eps} - K_s\|_{\cB(L^2(M))} < \frac{1}{6s}$ for all $0 < \eps < \eps_{\mathrm c}$.
Then~\eqref{sp:ordered-comparison} implies $\alpha_1^\eps < \frac{1}{2s}$, so every positive eigenvalue $\alpha_k^\eps$ satisfies $(\alpha_k^\eps)^{-1} - s > s$, while every negative eigenvalue $\alpha_{-k}^\eps < 0$ satisfies $(\alpha_{-k}^\eps)^{-1} - s < -s$.
Thus $(-s, s)$ contains no weighted chiral eigenvalue for $0 < \eps < \eps_{\mathrm c}$, and for every $k \ge 1$,
\begin{align*}
    \lambda_k^\eps(A) = \frac{1}{\alpha_k^\eps} - s \longrightarrow \lambda_k(A),
    \qquad
    \lambda_{-k}^\eps(A) = \frac{1}{\alpha_{-k}^\eps} - s \longrightarrow \lambda_{-k}(A)
\end{align*}
as $\eps \searrow 0$.
\end{proof}
\section{Convergence of weighted eigenspinors and projections}\label{sec:projections}
In this section we prove Theorems~\ref{thm:main-spinor} and~\ref{thm:main-proj}.
For every sequence $\eps_j \searrow 0$ and any normalized weighted chiral eigenspinors $\varphi^{\eps_j}_j \in \Dom(\D_{\eps_j})$ with bounded eigenvalues, we first show that $\{T_{\eps_j}\varphi^{\eps_j}_j\}$ admits a strongly convergent subsequence in both $L^2(M)$ and $L^2_A(M)$, from which Theorem~\ref{thm:main-spinor} follows directly.
We then deduce the quantitative estimates for the projections in Theorem~\ref{thm:main-proj} from Proposition~\ref{prop:cluster-apriori}.

\subsection{Compactness of normalized weighted eigenspinors}
Although the $L^2(M)$ and $L^2_A(M)$ norms need not be equivalent when $A \in \cP$ lacks a uniform positive lower bound, the estimate
\begin{align*}
    \|A\varphi\|_{L^2(M)} \le \sqrt{\Lambda}\|\varphi\|_{L^2_A(M)}
\end{align*}
allows us to use the shifted inverse $R_{s,\eps}$ together with~\eqref{eq:shift-norm} to obtain strong relative compactness in $L^2(M)$, and hence in~$L^2_A(M)$.

\begin{lemma}\label{final:spinor-compactness}
Let $\eps_j \searrow 0$, and let $\varphi^{\eps_j}_j \in \Dom(\D_{\eps_j})$ satisfy
\begin{align*}
    \D_{\eps_j}\varphi^{\eps_j}_j = \lambda_j A \varphi^{\eps_j}_j, \qquad
    \sup_j |\lambda_j| < \infty, \qquad
    \sup_j \|\varphi^{\eps_j}_j\|_{L^2_A(M_{\eps_j})} < \infty.
\end{align*}
Then $\{\widehat\varphi_j \coloneqq T_{\eps_j}\varphi^{\eps_j}_j\}$ is relatively compact in~$L^2(M)$.
Moreover, if $\lambda_j \to \nu$ and $\widehat\varphi_j \to \varphi$ in $L^2(M)$ along a subsequence, then $\varphi \in H^1(M,\Sigma_g M)$ satisfies $\D\varphi = \nu A\varphi$ and $\widehat\varphi_j \to \varphi$ in~$L^2_A(M)$.
\end{lemma}

\begin{proof}
By Proposition~\ref{prop:shift-uniform}, $R_{s,\eps_j} = (\D_{\eps_j} + sA)^{-1}$ exists for~$\eps_j < \eps_0$.
Since $(\D_{\eps_j} + sA)\varphi^{\eps_j}_j = (\lambda_j + s)A\varphi^{\eps_j}_j$ and $A\varphi^{\eps_j}_j = J_{\eps_j}A\widehat\varphi_j$, acting on both sides with $T_{\eps_j}R_{s,\eps_j}$ leads to
\begin{align}\label{final:compactness-reconstruction}
    \widehat\varphi_j
    = (\lambda_j + s)\widehat R_{s,\eps_j}A\widehat\varphi_j
    = R_s \xi_j + (\widehat R_{s,\eps_j} - R_s)\xi_j,
\end{align}
where $\xi_j \coloneqq (\lambda_j + s)A\widehat\varphi_j$.

Since $\|A^{1/2}\|_{L^\infty(M)} \le \sqrt{\Lambda}$ and $T_{\eps_j} \colon L^2_A(M_{\eps_j}) \to L^2_A(M)$ is an isometry,
\begin{align*}
    \|A\widehat\varphi_j\|_{L^2(M)}
    = \bigl\|A^{1/2}(A^{1/2}\widehat\varphi_j)\bigr\|_{L^2(M)}
    \le \sqrt{\Lambda}\,\|\widehat\varphi_j\|_{L^2_A(M)}
    = \sqrt{\Lambda}\,\|\varphi^{\eps_j}_j\|_{L^2_A(M_{\eps_j})},
\end{align*}
so $\{\xi_j\}$ is bounded in~$L^2(M)$.
Since $R_s$ is compact on $L^2(M)$ and $\|\widehat R_{s,\eps_j} - R_s\|_{\cB(L^2(M))} \to 0$ by~\eqref{eq:shift-norm}, \eqref{final:compactness-reconstruction} implies that $\{\widehat\varphi_j\}$ is relatively compact in~$L^2(M)$.

If $\lambda_j \to \nu$ and $\widehat\varphi_j \to \varphi$ in $L^2(M)$ along a subsequence, then $\xi_j \to (\nu + s)A\varphi$ in~$L^2(M)$.
Passing to the limit in~\eqref{final:compactness-reconstruction} shows that $\varphi = (\nu + s)R_s A\varphi \in H^1(M,\Sigma_g M)$, whence $(\D + sA)\varphi = (\nu + s)A\varphi$ and thus $\D\varphi = \nu A\varphi$.
Furthermore,
\begin{align*}
    \|\widehat\varphi_j - \varphi\|_{L^2_A(M)}
    = \|A^{1/2}(\widehat\varphi_j - \varphi)\|_{L^2(M)}
    \le \sqrt{\Lambda}\,\|\widehat\varphi_j - \varphi\|_{L^2(M)} \longrightarrow 0.
\end{align*}
In particular, $\|\varphi\|_{L^2_A(M)} = 1$ whenever $\|\varphi^{\eps_j}_j\|_{L^2_A(M_{\eps_j})} = 1$; if instead $\|\varphi^{\eps_j}_j\|_{L^2(M_{\eps_j})} = 1$, then $\|\varphi^{\eps_j}_j\|_{L^2_A(M_{\eps_j})} \le \sqrt{\Lambda}$ and strong $L^2(M)$ convergence preserves the $L^2$-norm.
\end{proof}

Combining Lemma~\ref{final:spinor-compactness} with Corollary~\ref{cor:main-eigen}, we obtain Theorem~\ref{thm:main-spinor}.

\begin{proof}[Proof of Theorem~\ref{thm:main-spinor}]
By Lemma~\ref{final:spinor-compactness}, along a subsequence $\widehat\varphi_j = T_{\eps_j}\varphi^{\eps_j}_j \to \varphi$ strongly in both $L^2(M)$ and $L^2_A(M)$, where $\varphi \in H^1(M,\Sigma_g M)$ satisfies $\D\varphi = \nu A\varphi$ and $\|\varphi\|_{L^2_A(M)} = 1$.
For $\nu = 0$, this produces $\varphi \in \ker\D \setminus \{0\}$ with $\|\varphi\|_{L^2_A(M)} = 1$.
The final statement for $\lambda_j = \lambda_{k+2h^+}^{\eps_j}(A)$ or $\lambda_{-(k+2h^-)}^{\eps_j}(A)$ follows directly from Corollary~\ref{cor:main-eigen}.
\end{proof}

Applying Lemma~\ref{final:spinor-compactness} successively to a finite family of weighted chiral eigenspinors, we obtain convergence along a common subsequence.

\begin{cor}\label{cor:finite-family-spinor}
Let $m \ge 1$ and $\eps_j \searrow 0$.
Suppose $\varphi^{\eps_j}_{j,1},\dots,\varphi^{\eps_j}_{j,m} \in \Dom(\D_{\eps_j})$ satisfy, for all $1 \le i, k \le m$,
\begin{align*}
    \D_{\eps_j}\varphi^{\eps_j}_{j,i} = \lambda_{j,i}A\varphi^{\eps_j}_{j,i}, \qquad
    \lambda_{j,i} \longrightarrow \nu_i \in \R, \qquad
    (\varphi^{\eps_j}_{j,i}, \varphi^{\eps_j}_{j,k})_{L^2_A(M_{\eps_j})} = \delta_{ik}.
\end{align*}
Then along a common subsequence, $\widehat\varphi_{j,i} \coloneqq T_{\eps_j}\varphi^{\eps_j}_{j,i} \to \varphi_i$ strongly in both $L^2(M)$ and $L^2_A(M)$ for all $1 \le i \le m$, with $\varphi_i \in \Eigen(\D,A,\nu_i)$ and $(\varphi_i, \varphi_k)_{L^2_A(M)} = \delta_{ik}$.
\end{cor}

\begin{proof}
By Lemma~\ref{final:spinor-compactness} for $\{\varphi^{\eps_j}_{j,1}\}$, along a subsequence $\widehat\varphi_{j,1} \to \varphi_1 \in \Eigen(\D,A,\nu_1)$ in both $L^2(M)$ and $L^2_A(M)$.
Passing successively to a further subsequence for $i = 2, \dots, m$ produces a single common subsequence along which $\widehat\varphi_{j,i} \to \varphi_i \in \Eigen(\D,A,\nu_i)$ in both $L^2(M)$ and $L^2_A(M)$ for all $1 \le i \le m$.
Since $T_{\eps_j} \colon L^2_A(M_{\eps_j}) \to L^2_A(M)$ is an isometry,
\begin{align*}
    (\varphi_i, \varphi_k)_{L^2_A(M)}
    = \lim_{j \to \infty}(\widehat\varphi_{j,i}, \widehat\varphi_{j,k})_{L^2_A(M)}
    = \lim_{j \to \infty}(\varphi^{\eps_j}_{j,i}, \varphi^{\eps_j}_{j,k})_{L^2_A(M_{\eps_j})}
    = \delta_{ik},
    \qquad 1 \le i, k \le m.
\end{align*}
\end{proof}

\subsection{Convergence of weighted projections}
Individual eigenspinors may converge only along subsequences.
For the projections onto the full cluster, the estimate in Proposition~\ref{prop:cluster-apriori}(ii) allows us to prove convergence with an explicit rate as $\eps\searrow 0$.

\begin{proof}[Proof of Theorem~\ref{thm:main-proj}]
The assertion on the ranks follows from Proposition~\ref{prop:cluster-apriori}(i).
To prove the two estimates simultaneously, let $H$ be either $L^2(M)$ or $L^2_A(M)$, and denote by $\Pi_{\eps,I}$ and $\Pi_\nu$ the $H$-orthogonal projections onto $E_\eps(I)$ and $\Eigen(\D,A,\nu)$, respectively.
We use the identity
\begin{align}\label{eq:cluster-projection-splitting}
    \Pi_{\eps,I}-\Pi_\nu
    =(\id-\Pi_\nu)\Pi_{\eps,I}-\Pi_\nu(\id-\Pi_{\eps,I}).
\end{align}

By Proposition~\ref{prop:cluster-apriori} and the continuous embedding $L^2(M)\hookrightarrow L^2_A(M)$, for every $\psi\in E_\eps(I)$ we have
\begin{align}\label{eq:cluster-subspace-dist}
    \|\psi-\Pi_\nu\psi\|_{L^2(M)}
    \le C\eps^{(q-1)/2}\sqrt{\tau_\eps}\|\psi\|_H.
\end{align}
Applying this estimate to $\psi=\Pi_{\eps,I}\eta$ for $\eta\in H$ implies
\begin{align}
    \|(\id-\Pi_\nu)\Pi_{\eps,I}\|_{\cB(H,L^2(M))}
    \le C\eps^{(q-1)/2}\sqrt{\tau_\eps}.
\end{align}

To estimate the second term in~\eqref{eq:cluster-projection-splitting}, we first observe that~\eqref{eq:cluster-subspace-dist} and the continuous embedding $L^2(M)\hookrightarrow H$ imply
\begin{align}
    \|\Pi_\nu\psi\|_H
    \ge \|\psi\|_H-\|\psi-\Pi_\nu\psi\|_H
    \ge \tfrac12\|\psi\|_H
\end{align}
for all sufficiently small~$\eps$.
Since the two spaces have the same dimension, $\Pi_\nu$ maps $E_\eps(I)$ isomorphically onto $\Eigen(\D,A,\nu)$.
For every $\varphi\in\Eigen(\D,A,\nu)$, choose $\psi\in E_\eps(I)$ with $\Pi_\nu\psi=\varphi$.
By the minimizing property of $\Pi_{\eps,I}$ and~\eqref{eq:cluster-subspace-dist},
\begin{align}
    \|\varphi-\Pi_{\eps,I}\varphi\|_H
    &\le \|\varphi-\psi\|_H
    =\|\Pi_\nu\psi-\psi\|_H\\
    &\le C\eps^{(q-1)/2}\sqrt{\tau_\eps}\|\psi\|_H
    \le 2C\eps^{(q-1)/2}\sqrt{\tau_\eps}\|\varphi\|_H.
\end{align}
Taking adjoints in $H$, we obtain
\begin{align}
    \|\Pi_\nu(\id-\Pi_{\eps,I})\|_{\cB(H)}
    =\|(\id-\Pi_{\eps,I})\Pi_\nu\|_{\cB(H)}
    \le C\eps^{(q-1)/2}\sqrt{\tau_\eps}.
\end{align}
The range of $\Pi_\nu(\id-\Pi_{\eps,I})$ lies in the fixed finite-dimensional space $\Eigen(\D,A,\nu)$, on which the $H$- and $L^2(M)$-norms are equivalent.
Hence the same estimate holds in $\cB(H,L^2(M))$.
Combining the two bounds in~\eqref{eq:cluster-projection-splitting}, we conclude that
\begin{align}
    \|\Pi_{\eps,I}-\Pi_\nu\|_{\cB(H,L^2(M))}
    \le C\eps^{(q-1)/2}\sqrt{\tau_\eps}.
\end{align}
Taking $H=L^2(M)$ and $H=L^2_A(M)$ proves the two estimates, respectively.
Composing the difference of the weighted projections with the inclusion $L^2(M)\hookrightarrow L^2_A(M)$ on the left and on the right establishes the estimates on $L^2_A(M)$ and $L^2(M)$, respectively.

When $\nu=0$, we have $\Eigen(\D,A,0)=\ker\D$ and $m=2h_0$, which proves the last assertion.
\end{proof}

\textbf{Conflict of Interest.} The authors have no conflicts to disclose.

\textbf{Acknowledgements.} Z.Q. thanks Prof. Tongzhu Li for continued support.

\textbf{Data Availability Statement.} Data sharing is not applicable to this article as no datasets were generated or analyzed during the current study.

\textbf{Declaration of generative AI and AI-assisted technologies in the manuscript preparation process.}
The authors used ChatGPT (OpenAI) to obtain feedback on mathematical arguments and to improve the clarity and presentation of the manuscript.
In particular, ChatGPT helped improve the original qualitative estimates obtained by the authors to a quantitative asymptotic expansion as stated in Theorem~\ref{thm:main-asymptotic} in this version.  
The authors critically reviewed and revised the resulting material, independently verified the mathematical arguments and references, and accept full responsibility for the accuracy and integrity of the final manuscript.

\bibliographystyle{amsplain}

\bibliography{weightedEigenvalue}

\end{document}